\documentclass[11pt]{amsart}

\usepackage{mathrsfs}
\usepackage{amssymb, amsmath, amsthm, mathrsfs}
\usepackage[backref]{hyperref}
\usepackage[alphabetic,backrefs,lite]{amsrefs}
\usepackage{amscd}   
\usepackage{fullpage}
\usepackage{tikz-cd}
\expandafter\let\csname pgf@arrow@code@cm |\endcsname\relax

\pgfqkeys{/tikz/commutative diagrams}{
  Maps to/.style={
    /tikz/commutative diagrams/Rightarrow,
    /tikz/commutative diagrams/maps to},
  Maps from/.style={
    /tikz/commutative diagrams/Leftarrow,
    /utils/exec=\pgfsetarrowsend{cm |}}
}
\usepackage{verbatim}
\usepackage{stmaryrd}
\usepackage{MnSymbol}
\usepackage{geometry}
\tikzset{
  symbol/.style={
    draw=none,
    every to/.append style={
      edge node={node [sloped, allow upside down, auto=false]{$#1$}}
    }
  }
}

\DeclareFontEncoding{OT2}{}{} 

\usepackage{xcolor}

\newtheorem{lemma}{Lemma}[section]
\newtheorem{theorem}[lemma]{Theorem}
\newtheorem*{theorem*}{Theorem}

\newtheorem{prop}[lemma]{Proposition}

\newtheorem{conj}[lemma]{Conjecture}

\newtheorem{claim*}{Claim}

\theoremstyle{definition}

\newtheorem{remark}[lemma]{Remark}

\newcommand{\A}{{\mathbb A}}
\newcommand{\G}{{\mathbb G}}

\newcommand{\C}{{\mathbb C}}
\newcommand{\F}{{\mathbb F}}
\newcommand{\Q}{{\mathbb Q}}
\newcommand{\R}{{\mathbb R}}

\newcommand{\Z}{{\mathbb Z}}

\newcommand{\Vbar}{{\overline{V}}}

\newcommand{\Xbar}{{\overline{X}}}
\newcommand{\Ybar}{{\overline{Y}}}

\newcommand{\Fbar}{{\overline{F}}}

\newcommand{\calO}{{\mathcal O}}
\newcommand{\calP}{{\mathcal P}}

\newcommand{\calV}{{\mathcal V}}

\DeclareMathOperator{\lcm}{lcm}
\DeclareMathOperator{\supp}{supp}
\DeclareMathOperator{\Frob}{Frob}

\DeclareMathOperator{\inv}{inv}

\DeclareMathOperator{\im}{im}

\DeclareMathOperator{\Hom}{Hom}

\DeclareMathOperator{\Gal}{Gal}

\DeclareMathOperator{\cores}{cores}
\DeclareMathOperator{\res}{res}

\DeclareMathOperator{\Br}{Br}

\DeclareMathOperator{\CH}{CH}

\DeclareMathOperator{\ord}{ord}

\DeclareMathOperator{\Sym}{Sym}

\DeclareMathOperator{\Pic}{Pic}

\DeclareMathOperator{\Spec}{Spec}

\DeclareMathOperator{\sep}{sep}

\DeclareMathOperator{\et}{et}

\DeclareMathOperator{\id}{id}

\DeclareMathOperator{\NS}{NS}

\DeclareMathOperator{\eff}{eff}

\numberwithin{equation}{section}
\numberwithin{table}{section}

 \ExplSyntaxOn

\NewDocumentCommand\stackar{ m O{} }
{
    \int_step_inline:nn { #1 }
    {
        \ar[->,shift~left=\fp_eval:n {(#1-1)/2*3 - (##1-1)*3 }pt,#2]
    }
}

\NewDocumentCommand\altstackar{ m O{} }
{
    \int_step_inline:nn { #1 }
    {
        \int_if_odd:nTF { ##1 }
        {
            \ar[->,shift~left=\fp_eval:n {(#1-1)/2*1.5 - (##1-1)*1.5 }pt,#2]
        }
        {
            \ar[<-,shift~left=\fp_eval:n {(#1-1)/2*1.5 - (##1-1)*1.5 }pt,#2]
        }
    }
}

\ExplSyntaxOff
\title{Transferring Conjecture (E) to symmetric powers and Weil restrictions}
\author{Francesca Balestrieri}
\address{Francesca Balestrieri\\ The American University of Paris\\
129 Rue de l'Universit\'{e}\\ 75007 Paris, France}
\email{fbalestrieri@aup.edu}
\date{\today}

\begin{document}

\begin{abstract} 
Let $X$ be a smooth, projective, geometrically integral variety over
a number field $k$. Suppose that, for all finite extensions $L/k$,
Conjecture (E)  holds for $X_L$ and
$\Br(X_L)/\Br_0(X_L)$ is finite. We prove that
Conjecture (E) holds for any smooth, projective, geometrically integral model of any symmetric power of $X$, over any finite extension of $k$. We also prove an analogous result for the Weil
restriction of $X$ to any subfield $k_0 \subseteq k$, over any
finite extension of $k_0$.    
\end{abstract}

\maketitle

\section{Introduction}
Let $X$ be a smooth, projective, geometrically integral variety over a number field $k$. In this paper, we want to study 0-cycles on $X$, which are generalisations of rational points, in the context of Conjecture (E), given as follows in the  reformulation due to van Hamel and Wittenberg of the original conjecture of Colliot-Thélène,
Sansuc, Kato and Saito \cite{CS81,KS86,Col95,Ham03,Wit}, which is the main conjecture on the arithmetic of 0-cycles, essentially stating that the Brauer-Manin obstruction completely captures their qualitative arithmetic behaviour.

\begin{conj}[Conjecture (E)] \label{conjE}   Let $X$ be a smooth, projective, geometrically integral variety over a number field $k$. We denote by $\CH_0(-)$ the Chow group, i.e. the group of 0-cycles modulo rational equivalence. 
For each $v\in\Omega_k$ we consider the modified Chow group
\[
 \CH'_0(X_{k_v}):=
 \begin{cases}
  \CH_0(X_{k_v}) & \text{if }v\text{ is finite},\\
  \CH_0(X_\R)/N_{\C/\R}\CH_0(X_\C) & \text{if } k_v=\R,\\
  0 & \text{if } k_v=\C,
 \end{cases}
\]
where $N_{\C/\R}$ denotes pushforward along $X_\C\to X_\R$. Then the complex
\[ \widehat{\CH_0(X)} \to \prod_{v \in \Omega_k} \widehat{\CH_0'(X_{k_v})} \to \Hom(\Br X, \Q/\Z)\]
is exact at the middle term, where $\widehat{M}:= \varprojlim_{n} M/n M$, and $\Br X$ denotes the Brauer group of $X$. The first map is the localisation map, and the second map is induced by the Brauer-Manin pairing.
\end{conj}

Motivated by the recent results of Liang, Liu, and Zhang \cite{LLZ}, which identify, under certain conditions, the Brauer group modulo constants for $X$ with that for smooth projective models of $\Sym^m_X$, for any $m \geq 1$,  and for the Weil restrictions, it is natural to ask whether we can exploit these new results and the role that the Brauer-Manin obstruction plays in Conjecture (E) to obtain some transfer results, where knowledge about Conjecture (E) holding for $X$ gets transferred to varieties birational to the symmetric powers or to the Weil restrictions. One result in this direction is by Chen and Zhang \cite{CZ24}, who proved the following: if $X$ is rationally connected and, for any finite extension $L/k$, the Brauer-Manin obstruction is the only one for weak approximation for rational points on $X_L$, then the Brauer-Manin obstruction is the only one for weak approximation for rational points on any smooth, projective, geometrically integral $Y$ birational to $\Sym^m_X$; this result, together with \cite[Theorems~A and~B]{Lia13}, gives the required transfer of Conjecture (E). In this paper, under a finiteness assumption on the Brauer group of $X$ modulo constants over all finite extensions of the base field $k$, we are able to prove the following more general transfer results, with weaker restrictions on the geometry of $X$.

\begin{theorem} \label{mainthm}
    Let $X$ be a smooth, projective, geometrically integral variety over a number field $k$. For any finite extension $L/k$, we assume that
    \begin{enumerate}
        \item Conjecture (E) holds for $X_L$;
        \item $\Br(X_L)/\Br_0(X_L)$ is finite.
    \end{enumerate}
    Let $m \geq 1$ and let $Y$ be a smooth, projective, geometrically integral variety over $k$ which is birational over $k$ to $\Sym^m_X$. Then, for any finite extension $L/k$, Conjecture (E) holds for $Y_L$.
\end{theorem}

In a similar spirit, and given that the Weil restriction plays an important role in the proof of Theorem \ref{mainthm}, we also prove an analogous transfer result for the Weil restrictions.
\begin{theorem}\label{thmweil}
     Let $K/k$ be a finite extension of number fields and let $X$ be a smooth, projective, geometrically integral variety over $K$.  For any finite extension $M/K$, we assume that
    \begin{enumerate}
        \item Conjecture (E) holds for $X_M$;
        \item $\Br(X_M)/\Br_0(X_M)$ is finite.
    \end{enumerate}
    Then, for any finite extension $F/k$, Conjecture (E) holds for $\mathfrak R_{K/k}(X)_F$, where $\mathfrak R_{K/k}(X)$ denotes the Weil restriction of $X$ over $K/k$.
\end{theorem}

While proving the above theorems, we also prove the following result, which might be of independent interest, and which has a nice application for K3 surfaces (see Remark \ref{rem:K3}).

\begin{prop}[Proposition \ref{prop5}]
    Let $V$ be a smooth, projective, geometrically integral variety over a number field $F$. Suppose that $\Br(V)/\Br_0(V)$ is finite, and that, for any $d \in \Z$, any $n \geq 1$, any finite $S \subset \Omega_F$, and any $z = (z_v) \in Z_{0, \Omega_F}^d(V)^{\Br}$, there is a $y \in \CH_0(V)$ such that $\deg(y) = d$ and $[(y)_{F_v}]_n = [z_v]_n$ in $\CH'_0(V_{F_v})/n$ for all $v \in S$. Then, for all
    $u = ((u_{v,n})_{n \geq 1})_{v \in \Omega_F} \in \left( \prod_{v \in \Omega_F} \widehat{\CH_0'(V_{F_v})} \right)^{\Br}$, we have that $u \in \im \left( \widehat{\CH_0(V)} \to  \prod_{v \in \Omega_F} \widehat{\CH_0'(V_{F_v})}\right)$.
\end{prop}

\subsection{Proof strategy outline} We briefly outline here the strategy of the proof of Theorem \ref{mainthm} (the proof of Theorem \ref{thmweil} is similar). Fix $m \geq 1$, a finite extension $F/k$ and a smooth, projective, geometrically integral variety $Y$ over $k$ birational over $k$ to $\Sym^m_X$. 
Let $u := ((u_{v,n})_{n \geq 1})_{v \in \Omega_F} \in \left(\prod_v \widehat{\CH'_0(Y_{F_v})}\right)^{\Br}$. We need to show that there is some global class $\tilde{u} \in \widehat{\CH_0(Y_{F})}$ such that, for any $n \geq 1$ and any $v \in \Omega_F$, we have $[(\tilde{u})_{F_v}]_n = u_{v, n}$, where $[-]_n$ denotes the image in $\CH'_0(Y_{F_v})/n$. 

The very high level strategy is quite simple: we pass from the local data on $Y$ to local data on $X$, use our assumption on $X$ that Conjecture (E) holds to obtain a global class on $X$, and then  go back from $X$ to $Y$ to get a global class in the completed Chow group. The hard part,
as we will see, is going back from $X$ to $Y$ in a structured enough way.
Indeed, for a fixed modulus $n$, we will work with a tower $K/L/F$ with $[K:L]=m$
and use Conjecture (E) to obtain a class of degree $1$ in
$\CH_0(X_K)$. If this class were represented by a $K$-point
$x$ of $X$, the unordered $m$-tuple of its conjugates over $L$ would
give us an $L$-point of $\operatorname{Sym}^m_X$. In general, however,
we cannot even assume that the pushforward of our class to $X_L$,
which has degree $m$, is representable by an effective 0-cycle. To solve this difficulty, using Karpenko's Weil transfer
we can take the exterior product (instead of the sum, as we would with the pushforward to $X_L$) of the conjugates of our class of degree 1, giving a class of
degree 1 on $\mathfrak R_{K/L}(X_K)$; for a $K$-point, this product
is simply the class of the tuple of its conjugates.
At each place $w$ of $L$ we are interested in, we choose points $x_\nu\in X(K_\nu)$, one for each $\nu\mid w$, whose conjugates over $L_w$ together give a point in the common open of $\Sym^m_{X_L}$ and $Y_L$ representing the prescribed class modulo $n$; we then make our class of degree 1 on $X_K$ approximate the $x_\nu$'s modulo $n$.
Since Karpenko's Weil transfer respects congruences,
applying the graph correspondence associated with
$\mathfrak R_{K/L}(X_K)\dashrightarrow Y_L$ then gives us a global
class of degree~$1$ on $Y_L$ with the required local congruences. A second difficulty is that, after pushing this class down to $Y_F$ and correcting its degree, we
still need to make the approximations compatible as $n$ varies, in order to have a class in the completed Chow group; as we will see, to do so the main idea is to ensure that the error, once divided by $n$, is itself orthogonal to the Brauer group. 

In more details (and with pointers to the relevant sections and results in the paper), our strategy consists of three main steps:
\begin{enumerate}
    \item \emph{Going from $Y$ to $X$.} We fix a closed point on $X$ of degree $\tilde{d}$, $S \subset \Omega_F$ finite and $n \geq 1$. Let $\calP$ be the set of primes dividing $n \tilde{d}$. We choose $N$ to be a multiple of $n$ as in the proof of Proposition \ref{prop2} below.
    Proposition \ref{prop1} approximates $u$ in the Chow group modulo $N$ via $z \in Z_{0,\Omega_F}^d(Y_F)^{\Br}$ for some $d \in \Z$. Proposition \ref{prop3} gives a finite extension $L/F$, a finite superset $S' \subset \Omega_F$ of $S$, and some adelic point $(y_w)_w \in Y_L(\A_L)^{\Br(Y_L)\{\calP\}}$ such that, for each $v \in S'$, we have that $\sum_{w|v} \rho_{L_w/F_v, \ast}(y_w)$ approximates $z_v$ in the Chow group modulo $N$, where $\rho_{L_w/F_v}: Y_{L_w} \to Y_{F_v}$ is the natural map. Using \cite{LLZ}, Proposition \ref{prop1_2} gives an extension $K/L$ with $[K:L] = m$ and an adelic point $(x_\nu)_\nu \in X_K(\A_K)^{\Br(X_K)\{\calP\}}$ such that, for each $w$ above a place in $S'$, $\sum_{\nu | w} (\rho_{\nu/w})_\ast (x_\nu) = \Lambda_{L_w}(y'_w)$ for some $y'_w \in U(L_w)$ with $[y'_w]_n = [y_w]_n$ in $\CH_0(Y_{L_w})/n$, where $\rho_{\nu/w} : X_{K_\nu} \to X_{L_w}$ is the natural map, and $\Lambda_{L_w}$ is the bijection in \S \ref{sec:3} from the distinct $L_w$-points on the $m$-th symmetric power of $X_{L}$ to effective separable 0-cycles on $X_{L_w}$ of degree $m$, and $U$ is a common open to both $Y$ and $\Sym_X^m$. Any new Brauer classes that might appear over $L$ or $K$ are controlled here by working over the $\calP$-primary part of the Brauer groups and by using Lemma \ref{lemsurj}.

    \item \emph{Using our assumptions on $X$ to get a global class and using Karpenko's Weil transfer to transfer this class back to $Y$.} In Lemma \ref{lem4}, we then use the assumption that Conjecture (E) holds on $X_K$ to obtain a global class $\tilde{x} \in \CH_0(X_K)$ with $\deg(\tilde{x}) = 1$ and $\tilde{x}$ approximating $x_\nu$ modulo $n$ in the Chow group. Using Karpenko's Weil transfer (see Section \ref{sec:weil}) and the graph of $\mathfrak R_{K/L}(X_K) \dashrightarrow Y_L$, in Proposition \ref{prop4} we obtain a global class $\tilde{y} \in \CH_0(Y_L)$ of degree 1 approximating $y_w$ modulo $n$ in the Chow group for each $w$ above a place in $S'$.
    As already mentioned, Karpenko's Weil transfer geometrically sends $\tilde{x}$ to the exterior product of its conjugates, and is compatible with congruences and base change (see Lemma \ref{lemweil}).
    
    \item \emph{Constructing a completed global class on $Y$.} By Proposition \ref{prop2}, we can push the global class $\tilde{y}$ down to $Y_F$ and correct its degree to $d$. As already noted, the difficulty here is that, a priori,
the approximations obtained for different $n$ need not be compatible. The key observation in Proposition \ref{prop5} is that, by approximating modulo $2n\#(\Br(Y_F)/\Br_0(Y_F))$ and using the degree map outside a finite set of places (see Lemma \ref{lem1}(ii)), we can ensure that the error in our approximation, once divided by $n$, is itself orthogonal to the Brauer group. We can then iteratively approximate the divided errors. More precisely, setting $u^{(1)}:=u$ and applying the above observation to $u^{(j)}$ with $n=j+1$, we inductively obtain
$u^{(j)}=((y_j)_{F_v})_v+(j+1)u^{(j+1)}$
with $y_j\in\operatorname{CH}_0(Y_F)$ and $u^{(j+1)}$ orthogonal to the Brauer group. Hence, for any $r\geq 1$, we have
$
u-\left(\left(\sum_{j=1}^{r}j! y_j\right)_{F_v}\right)_v
=(r+1)! u^{(r+1)}.
$
Since $n\mid j!$ for all $j\geq n$, the partial sums stabilise modulo every $n\geq 1$. Hence, we have a global class $\tilde u:=\sum_{j\geq 1}j! y_j \in \widehat{\CH_0(Y_F)}$ which locally approximates $u$ modulo any $n$ and at any place $v \in \Omega_F$, as required.
\end{enumerate}

\subsection{Notation}\label{sec:1-1}
Throughout, we let $k$ be a number field, we fix an algebraic closure $\bar k$
of $k$, and we write $\Omega_k$ for the set of places of $k$, $k_v$ for the
completion of $k$ at $v\in\Omega_k$ and $\A_k$ for the ring of adèles of $k$.
Unless otherwise specified, $X$ will be a smooth, projective, geometrically
integral variety over $k$. For any field extension $F/k$, we write
$X_F:=X\times_{\Spec k}\Spec F$ and $\overline X:=X_{\bar k}$.
Since $X$ is proper, we have $X(\A_k)=\prod_{v\in\Omega_k}X(k_v)$.

We write $X_{\mathrm{cl}}$ for the set of closed points of $X$ and
$\kappa(x)=k(x)$ for the residue field of $x\in X_{\mathrm{cl}}$. Recall that
the group of $0$-cycles on $X$ is given by $Z_0(X):=\bigoplus_{x\in X_{\mathrm{cl}}}\Z x$,
and that the degree map $\deg_k:  Z_0(X)\to\Z$ is given by
$\sum_x n_x x\mapsto\sum_x n_x[\kappa(x):k]$. We write  $Z_0^d(X)$ to be the set of 0-cycles of degree $d$ on $X$, and we let $Z^d_{0, \Omega_k}(X) := \prod_{v \in \Omega_k} Z_0^d(X_{k_v})$. 
We write $\CH_0(X)$ for the Chow group of $0$-cycles on $X$, i.e. the
quotient of $Z_0(X)$ by the subgroup of $0$-cycles rationally equivalent to
zero. We denote by $[z]\in\CH_0(X)$ the class of $z\in Z_0(X)$. 
The degree map induces a map $\deg : \CH_0(X)\to\Z$.
Let $f:  Y\to X$ be a proper morphism of $k$-varieties.
We recall that, for any $y\in Y_{\mathrm{cl}}$, we have
\[
 f_*[y]=[\kappa(y):\kappa(f(y))]\,[f(y)]\in\CH_0(X).
\]
In particular, for any $a\in\CH_0(Y)$ and any extension $F/k$, we have
$\deg(f_*a)=\deg(a)$ and $(f_*a)_F=(f_F)_*a_F\in\CH_0(X_F)$,
where $a_F\in\CH_0(Y_F)$ denotes the base change of $a$ to $F$.
Moreover, if $F/k$ is finite and $\rho_{F/k}:  X_F\to X$ is the natural
map, then, for any $c\in\CH_0(X)$, we have that $(\rho_{F/k})_*c_F=[F:k]c\in\CH_0(X)$.

We say that $z=\sum_x n_x x\in Z_0(X_F)$ is \emph{effective} if $n_x\ge0$
for all $x$, and \emph{reduced effective} if $n_x\in\{0,1\}$ for all $x$.
For $m\ge1$, let $\Delta^m_X:=\bigcup_{1\le i<j\le m}\{x_i=x_j\}\subset X^m$
and let $Sym^m_X:=X^m/ S_m$ be the $m$-th
symmetric power of $X$, where $S_m$ acts by permuting the factors.
We will use the fact that, since $F$ has characteristic zero, we have a bijection
\[
 \Lambda_F: \bigl((X^m\setminus\Delta^m_X)/ S_m\bigr)(F) 
 \xrightarrow{\sim}  \{z\in Z_0(X_F): z\text{ reduced effective},\ \deg_F z=m\}.
\]
Indeed, to any Galois-invariant unordered tuple we associate the sum
of the closed points of $X_F$ corresponding to the Galois orbits of its entries; conversely, to $z$ we associate the unordered $m$-tuple of geometric points in its
support.

For any abelian group $M$ and any integer $n\geq 1$, we let $M[n]:=\ker(n:M\to M)$ and $M/n:=M/nM$. For each $a\in M$, we write
$[a]_n:=a+nM\in M/n,$ and $\widehat M:=\varprojlim_{n\ge1}M/n,$
where, whenever $n\mid m$, the transition map $M/m\to M/n$ sends $[a]_m$
to $[a]_n$. For each $u=(u_m)_{m\ge1}\in\widehat M$, we denote by
$u_n\in M/n$ the $n$-th component of $u$. For $\calP$ a set of primes, let $M\{p\}:=\bigcup_{r\geq 1} M[p^r]$ and $M\{\calP\}:=\bigoplus_{p\in\calP} M\{p\}$.

We let $\Br(X):=H^2_{\et}(X, \G_m)_{tors}$ denote the \emph{Brauer group of $X$}, and we let $\Br_0(X) := \im(\Br k \to \Br X)$, where the map is induced by the structure morphism $X \to \Spec k$, and we let $\Br_1(X):=\ker(\Br X \to \Br \Xbar)$ denote the \emph{algebraic Brauer group of $X$}. The \emph{Brauer--Manin pairing} $
\langle -, - \rangle_{BM}: X(\A_k) \times \Br(X) \to \Q/\Z$ is given by $((x_v)_v, \alpha ) \mapsto \sum_{v \in \Omega} \mathrm{inv}_v(\alpha(x_v))$, where $\inv_v: \Br k_v \to \Q/\Z$ are the local invariants coming from class field theory. 
For $\alpha \in \Br(X)$, we define the \emph{set of adelic points orthogonal to $\alpha$} to be
$X(\A_k)^{\alpha}\coloneq\{x\in X(\A_k)\;:\; \langle x,\alpha\rangle_{BM}=0\}.$
For a subset $B \subset \Br(X)$, we define the \emph{set of adelic points orthogonal to $B$} to be
$X(\A_k)^{B }=\bigcap_{\alpha\in B} X(\A_k)^{\alpha}.$ We denote by $X(\A_k)^{\Br}$ the Brauer-Manin set for rational points on $X$. Using corestriction and the additive group structure on the set of 0-cycles, the Brauer-Manin pairing can be extended to 0-cycles, and is compatible with descending to the Chow groups. We denote by $Z_{0, \Omega_k}(X)^{\Br}$ and $(\prod_{v}\CH_{0}(X_{k_v}))^{\Br}$ the analogous Brauer-Manin sets for 0-cycles and Chow classes; we use the similar notations $Z_{0, \Omega_k}(X)^{B}$ and $(\prod_{v}\CH_{0}(X_{k_v}))^{B}$ for any  $B \subset \Br X$.

\subsection*{AI statement} The author initially used GPT-6.1--6.2 Sol for assistance in some of the literature search. In particular, the reference to Karpenko's Weil transfer, found by Sol, solved a key issue in an earlier draft of the paper, where the author was trying to use a much less structured tool to do the transfer in \S\ref{sec:weil}, which was not powerful enough to then get a completed class; Sol also then helped with integrating Karpenko's Weil transfer into some of the proofs in \S\ref{sec:weil}. After GPT-6.3 Astra came out, the author used it to proofread and review a completed earlier draft; Astra improved some of the proofs and, moreover, removed one extra condition (on the surjectivity of the restriction maps of the relevant quotients of Brauer groups over all finite extensions of the base field) initially present in earlier versions of the main theorems, via the idea of using the primary parts of the relevant Brauer groups (see Lemma \ref{lemsurj}). Apart from what was mentioned above, all the other ideas in the statements and in the proofs of the results in this paper, the overall proof strategy, and the writing are the author's. The complete Lean formalisation of the paper, done by GPT-6.3 Astra, can be found at \url{https://github.com/fbalestrieri/papers_lean_formalisation}; the Lean code compiled on several kernels (including con-leche, con-ron, nanoda).  

\section{Preliminaries}

In this section, we prove some (mostly standard) preliminary results, which we will need in the proofs of our main theorems. 
We start by recording that, under the finiteness of the algebraic Brauer group modulo constants, the geometric Picard group is torsion-free and the degree mod $n$ map is an isomorphism outside a finite set of places; we will use the injectivity of this isomorphism to force elements in $\CH_0(V_{L_v})/n $ having the same degree mod $n$ to be equal.

\begin{lemma} \label{lem1}Let $V$ be a smooth, projective, geometrically integral variety over a number field $L$. 
    If $\Br_1(V)/\Br_0(V)$ is finite, then
    \begin{itemize}
        \item [(i)] $\Pic(\Vbar)$ is torsion-free as a $\Z$-module;
        \item [(ii)] for all $n \geq 1$, there is a finite set of places $S \subset \Omega_L$, containing all the infinite places and the places above $n$, such that the degree mod $n$ map $\deg \bmod n: \CH_0(V_{L_v})/n \to \Z/n $ is an isomorphism for all $v \notin S$.
    \end{itemize}
\end{lemma}

\begin{proof}
$(i)$ By the Hochschild-Serre spectral sequence and the fact that $H^3(L, \overline{L}^\times) = 0$ for $L$ a number field, we have that $\Br_1(V)/\Br_0(V) = H^1(L, \Pic \Vbar)$ is finite. Fix a prime $\ell$. Applying cohomology to the short exact sequence
\[
0 \to \Pic \Vbar[\ell] \to \Pic \Vbar \xrightarrow{\ell} \ell \Pic \Vbar \to 0
\]
yields the exact sequence
\begin{equation}\label{ses1}
0 \to (\ell \Pic \Vbar)^{\Gamma_L}/\ell (\Pic \Vbar^{\Gamma_L}) \to H^1(L, \Pic \Vbar[\ell]) \xrightarrow{\alpha} H^1(L, \Pic \Vbar).
\end{equation}
Suppose, for a contradiction, that $\Pic \Vbar[\ell] \neq 0$. Then $H^1(L, \Pic \Vbar[\ell])$ is infinite. Moreover, we have that $(\ell \Pic \Vbar)^{\Gamma_L}/\ell (\Pic \Vbar^{\Gamma_L})$ is finite, since $(\ell \Pic \Vbar)^{\Gamma_L}/\ell (\Pic \Vbar^{\Gamma_L})$ injects into $\Pic \Vbar^{\Gamma_L}/\ell (\Pic \Vbar^{\Gamma_L})$ and $\Pic \Vbar^{\Gamma_L}$ is finitely generated: indeed, taking cohomology of the short exact sequence
\[ 0 \to \Pic^0_{V/L}(\overline{L}) \to \Pic \Vbar \to \NS(\Vbar) \to 0 \]
yields an exact sequence
\[ 0 \to \Pic^0_{V/L}(L) \to (\Pic \Vbar)^{\Gamma_L} \to \NS(\Vbar)^{\Gamma_L}; \]
since $V$ is proper, $\Pic^0_{V/L}$ is an abelian variety, implying that $\Pic^0_{V/L}(L)$ is finitely generated by the Mordell-Weil theorem;  on the other hand, $ \NS(\Vbar)^{\Gamma_L}$ is also finitely generated, since the Néron-Severi group is finitely generated. Hence, together with the exactness of \eqref{ses1}, we have that 
\[\alpha(H^1(L, \Pic \Vbar[\ell])) = H^1(L, \Pic \Vbar[\ell])/((\ell \Pic \Vbar)^{\Gamma_L}/\ell (\Pic \Vbar^{\Gamma_L}))\]
is infinite, which is a contradiction since $\alpha(H^1(L, \Pic \Vbar[\ell])) \subset H^1(L, \Pic \Vbar) = \Br_1(V)/\Br_0(V)$ and the right-hand side is finite by assumption. Hence, $\Pic \Vbar[\ell] = 0$ for all primes $\ell$, that is, $\Pic \Vbar$ is torsion-free.\\

$(ii)$ Fix $n \geq 1$. Choose a finite set $S$ of places of $L$ containing all the infinite places of $L$ and all the places above $n$, and large enough that there exists a smooth projective model $\mathcal V$ of $V$ over $\calO_{L, S}$ with geometrically integral fibres. Fix $v \notin S$ and let $Y/\F_{q}$ be the special fibre over the finite residue field $\F_{q}$. By Saito-Sato \cite[Cor. 0.10]{SS} and Kato-Saito \cite{KS} (see also \cite[Thm 9.2]{KSch}), we have isomorphisms
\[
\phi: \CH_0(V_{L_v})/n \xrightarrow[\text{specialisation}]{\sim} \CH_0(Y)/n \xrightarrow[\text{reciprocity}]{\sim} \pi_1^{ab}(Y)/n.
\]
By Kummer theory, we have that $H^1(\Vbar, \mu_n) = \Pic \Vbar[n] = 0$ by $(i)$. Since over $\overline{L}$ we have (non-canonically unless $n = 2$) that $\mu_{n, \overline{L}} \cong \Z/n$ after choosing a primitive root of unity, and since $v$ is a place of good reduction and $n$ is invertible, after smooth proper base change we also have that $H^1(Y_{\overline{\F}_q}, \Z/n) = 0$. 
Since $Y$ is geometrically connected, we have the short exact sequence
\[
0 \to \pi_1(\Ybar) \to \pi_1(Y) \xrightarrow{\pi} \Gamma_{\F_q} \to 0.
\]
The surjection $\pi$ induces a surjection $\pi: \pi_1^{ab}(Y)/n \to \Gamma_{\F_q}/n$. To show that $\pi$ is also injective, let $a \in \ker(\pi)$ and assume, for a contradiction, that $a \neq 0$. 
Since $\pi_1^{ab}(Y)/n$ is profinite (being the quotient of a profinite group by a closed normal subgroup), the intersection of all its open subgroups is trivial. There exists an open subgroup $U \subset \pi_1^{ab}(Y)/n$ with $a \notin U$, and we can take $G:= ( \pi_1^{ab}(Y)/n) /U$. We note that $G$ is finite and abelian since $U$ is open and $G$ is the quotient of an abelian group; moreover, $G$ has exponent dividing $n$. Write $G = \Z/d_1 \oplus \cdots \oplus \Z/d_r$, with $d_i | n$. Consider the continuous surjective quotient $q:  \pi_1^{ab}(Y)/n \to G$, and write $q(a) = (a_1,..., a_r)$. Then $q(a) \neq 0$ by construction and so there is some $i$ with $a_i \neq 0$. Since $d_i | n$, we have the composite
\[
\chi : \pi_1^{ab}(Y)/n \xrightarrow{q} G \xrightarrow{pr_i} \Z/d_i \hookrightarrow  \Z/n
\]
with $\chi(a) \neq 0$. But the character $\chi:  \pi_1^{ab}(Y)/n \to \Z/n$ factors through $\Gamma_{\F_q}/n$, since its restriction to $\pi_1(Y_{\Fbar_q})$ is in $H^1(Y_{\Fbar_q}, \Z/n) = 0$. Since $a \in \ker(\pi)$, the character $\chi$ satisfies $\chi(a) = 0$ in $\Z/n$, which contradicts $\chi(a) \neq 0$. Hence, $\ker(\pi) = 0$ and we have an isomorphism
 $\pi: \pi_1^{ab}(Y)/n \xrightarrow{\sim} \Gamma_{\F_q}/n$. Since $\Gamma_{\F_q} = \widehat{\Z}$, with the arithmetic Frobenius $\Frob_q \in \Gamma_{\F_q}$ corresponding to $1 \in \widehat{\Z}$, we have that $\Gamma_{\F_q}/n = \Z/n$. Hence, we have an isomorphism $\pi: \pi_1^{ab}(Y)/n \xrightarrow{\sim} \Z/n$. 

 We now show that the map $\pi \circ \phi$ is the degree mod $n$ map. Since specialisation preserves degrees (see e.g. \cite[Prop 1.10(i)]{CTP}), we just need to show that the reciprocity isomorphism \[\CH_0(Y)/n \xrightarrow[\text{reciprocity}]{\sim} \pi_1^{ab}(Y)/n \cong \Gamma_{\F_q}/n \cong \Z/n\]
 is the degree mod $n$ map. Let $y \in Y$ be a closed point with degree $d:= [\F_q(y): \F_q]$, so that $\F_q(y) = \F_{q^d}$. The reciprocity map sends the class $[y] \in \CH_0(Y)$ to the arithmetic Frobenius at the residue field $\F_{q^d}$ of $y$, so its image in $\Gamma_{\F_q}$ is $\Frob^d_{\F_q}$. Under the isomorphism $\Gamma_{\F_q}/n \cong \Z/n$ we have that $\Frob^d_{\F_q} \mapsto d \bmod n$. By additivity, we thus have that $[z := \sum_{y_i \in Y} n_{y_i} y_i] \mapsto \sum_{y_i \in Y} n_{y_i} [ \F_q(y_i): \F_q]$, that is, $[z] \mapsto \deg(z) \bmod n$, as required. 
\end{proof}

Let $V$ be a smooth, projective, geometrically integral variety over a number
field $F$. Next, we record the well-known fact that  $u \in \prod_v \widehat{\CH_0'(V_{F_v})}$ being orthogonal to the constant Brauer group $\Br_0(V)$ forces the same degree at all finite places (and the corresponding parity at real places in the modified Chow group). By \cite[Rem 1.1(i)]{Wit}, Conjecture (E) for $\Spec(F)$ follows by applying $\Hom(-, \Q/\Z)$ to the fundamental short exact sequence of class field theory
\begin{equation}\label{ses2} 0 \to \Br(F) \to \bigoplus_{v \in \Omega_F} \Br(F_v) \xrightarrow{\sum_v \inv_v} \Q/\Z \to 0.\end{equation}
We recall that the local invariant map $\inv_v : \Br(F_v) \xrightarrow{\sim} \Q/\Z$ is an isomorphism for $v$ finite,  $\inv_v : \Br(F_v) \xrightarrow{\sim} \frac{1}{2}\Z/\Z$ is an isomorphism for $v$ real, and $\Br(F_v) = 0$ for $v$ complex; moreover, $\Hom(\Q/\Z, \Q/\Z) = \widehat{\Z}$ and $\Hom(\frac{1}{2}\Z/\Z, \Q/\Z) = \Z/2$.
Applying the contravariant functor $\Hom(-, \Q/\Z)$ to the short exact sequence \eqref{ses2} yields the exact sequence
\begin{equation}\label{Zhat}
0 \to \widehat{\Z} \xrightarrow{\Delta} \prod_{v \textrm{ finite}} \widehat{\Z} \times \prod_{v \textrm{ real}} \Z/2 \xrightarrow{\xi} \Hom(\Br(F), \Q/\Z) \to 0.
\end{equation}

\begin{lemma} \label{lem2}
Let $V$ be a smooth, projective, geometrically integral variety over a number field $F$, and let $s: V \to \Spec F$ be its structure morphism. Let $u = ((u_{v,n})_{n \geq 1})_v \in \prod_v \widehat{\CH_0'(V_{F_v})}$ and let the degree (given by proper pushforward) $\deg(u) := s_\ast(u)$ be given place-wise by
\[
\deg_v(u) :=
\begin{cases}
    (\deg(u_{v,n}) \bmod n)_{n \geq 1} \in \widehat{\Z} & \textrm{if $v$ is finite,}\\
    \deg(u_{v,2}) \bmod 2 \in \Z/2 & \textrm{if $v$ is real.}\\
\end{cases}
\]
Then $u$ is orthogonal to $\Br_0(V)$ if and only if there is some $d \in \widehat{\Z}$ such that $\Delta(d) = (\deg_v(u))_{v \textrm{ finite or real}}$.
\end{lemma}

\begin{proof}
Let $\alpha \in \Br(F)$. Using the projection formula for the structure morphism $s: V \to \Spec F$ yields
\[
\langle u, s^{\ast}(\alpha) \rangle_{BM} = \langle s_{\ast}(u), \alpha \rangle_{BM} = \sum_{v \textrm{ finite or real}} \deg_v(u) \inv_v \alpha_v.
\]
The map $\xi$ in \eqref{Zhat} sends $(\deg_v(u))_{v \textrm{ finite or real}}$ to the map $\alpha \mapsto \langle s_{\ast}(u), \alpha \rangle_{BM}$. Since $\Br_0(V) = s^\ast(\Br(F))$, the exactness of the sequence \eqref{Zhat} yields: $u$ is orthogonal to $\Br_0(V)$ if and only if $(\deg_v(u))_{v \textrm{ finite or real}} \in \ker(\xi)$ if and only if $(\deg_v(u))_{v \textrm{ finite or real}} \in \im(\Delta)$, as required.
\end{proof}

The following is a standard result.
\begin{lemma} \label{lem3}
   Let $V$ be a smooth, projective, geometrically integral variety over a number field $F$. Let $\alpha_1, ..., \alpha_n \in \Br(V)$ and let $S \subset \Omega_F$ be a finite set of places. Then there exists a finite set of places $S' \subset \Omega_F$ containing $S$ and all the infinite places, such that, for all $v \notin S'$, we have that $V(F_v) \neq \emptyset$ and, for all finite extensions $L/F_v$ and all $x \in V(L)$, we have $\alpha_i(x) = 0$ in $\Br(L)$ for all $i = 1, ..., n$.  
\end{lemma}
\begin{proof} Let $S' \subset \Omega_F$ be a finite set of places containing $S$.
    Enlarging $S'$ if necessary, we can assume that $V$ has a smooth projective model $\mathcal V$ with geometrically integral fibres over $\calO_{F, S'}$ and that $\alpha_1, ..., \alpha_n$ extend to elements in $\Br(\calV)$. For $v \notin S'$, by properness, for any finite extension $L/F_v$ and $x \in V(L)$, we have that $x \in \calV(\calO_L)$, meaning that $\alpha_i(x) \in \Br(\calO_L) = 0$ for all $i=1, ..., n$. Finally, enlarging $S'$ further if necessary, by the Lang-Weil estimates, smoothness, and Hensel's lemma we have that $V(F_v) \neq \emptyset$, as required. 
\end{proof}

Finally, we record a result on when restriction induces an isomorphism on the primary parts of the Brauer groups modulo constants at a finite set of primes.

\begin{lemma}\label{lemsurj}
    Let $V$ be a smooth, projective, geometrically integral variety over a number field $F$. Suppose that $\Br(V)/\Br_0(V)$ is finite. Let $\calP$ be a finite set of primes. Then there is a finite Galois extension $M_{\calP}/F$ such that, for any finite extension $L/F$ linearly disjoint from $M_{\calP}$ over $F$, the restriction map 
    \[
    \left(\Br(V)/\Br_0(V) \right)\{ \calP\} \xrightarrow{\sim} \left(\Br(V_L)/\Br_0(V_L) \right)\{\calP\}
    \]
    is an isomorphism. 
\end{lemma}
\begin{proof}
    Since, by Lemma \ref{lem1}(i), $\Pic \Vbar$ is torsion-free, it follows that $\Pic^0(\Vbar) = 0$ (since any positive-dimensional abelian variety
over $\overline{F}$ has nontrivial torsion), and so $\Pic \Vbar = \NS \Vbar$ is finitely generated. For any finite extension $K/F$, the Hochschild-Serre spectral sequence, together with $H^3(K, \overline{K}^\times) = 0$ for number fields, yields an exact sequence
\begin{equation}\label{hochserre}
0 \to H^1(K, \Pic \Vbar) \to \Br(V_K)/\Br_0(V_K) \to \Br \Vbar^{\Gamma_K} \xrightarrow{\partial_K} H^2(K, \Pic \Vbar).
\end{equation}
We note that the group $\Br \Vbar^{\Gamma_F}$ is finite, since both the image and the cokernel of the map $\Br(V) \to \Br(\Vbar)^{\Gamma_F}$ are finite (by assumption and by e.g. \cite[Thm 2.1]{CTS}). For each $p \in \calP$, we let $p^{e_p}$ be the exponent of $\Br(\Vbar)^{\Gamma_F}\{p\}$. Let $M/F$ be a finite Galois extension such that the action of $\Gamma_M$ is trivial on $\Pic \Vbar$ and on $\Br(\Vbar)[p^{e_p + 1}]$ for all $p \in \calP$; such a finite extension $M/F$ exists since $\Pic \Vbar$ is finitely generated and $\Br(\Vbar)[p^{e_p + 1}]$ is finite for all $p \in \calP$. Moreover, we can extend $M/F$ if necessary so that the finite group $\partial_F(\Br \Vbar^{\Gamma_F})$ is contained in the image of the inflation map $\inf_{M/F}: H^2(\Gal(M/F), \Pic \Vbar) \to H^2(F, \Pic \Vbar)$. 
Let $L/F$ be linearly disjoint from $M$ over $F$. Then restriction induces an isomorphism $\iota: \Gal(ML/L) \xrightarrow{\sim} \Gal(M/F)$. Hence, $\Br(\Vbar)[p^{e_p + 1}]^{\Gamma_L} = \Br(\Vbar)[p^{e_p + 1}]^{\Gamma_F}$. Now, an element  $\alpha \in \Br \Vbar^{\Gamma_L}$ of order $p^{e_p + \epsilon}$ with $\epsilon \geq 1$ would satisfy $\ord(p^{(\epsilon - 1)} \alpha) = p^{e_p + 1}$ in $\Br(\Vbar)[p^{e_p + 1}]^{\Gamma_F}$, which contradicts the definition of $e_p$. Thus, for $\alpha \in \Br \Vbar^{\Gamma_L}\{p\}$, we have $\ord(\alpha) \mid p^{e_p}$, and so $\Br(\Vbar)^{\Gamma_L}\{p\} = \Br(\Vbar)^{\Gamma_F}\{p\}$.

Now, because of the triviality of the actions, we have that $H^1(M, \Pic \Vbar) = \Hom(\Gamma_M, \Pic\Vbar) =  0$ and $H^1(ML, \Pic \Vbar) = \Hom(\Gamma_{ML}, \Pic\Vbar) = 0$, since continuous homomorphisms from profinite groups to discrete torsion-free groups are trivial. By inflation-restriction, we thus have an isomorphism $\res_{L/F}: H^1(F, \Pic \Vbar) \xrightarrow{\sim} H^1(L, \Pic \Vbar)$, and an injective map $\inf_{ML/L}: H^2(\Gal(ML/L), \Pic\Vbar) \to H^2(L, \Pic\Vbar)$.
By our choice of $M$, for each $\alpha \in \Br(\Vbar)^{\Gamma_L}\{p\} = \Br(\Vbar)^{\Gamma_F}\{p\}$, there is some $\beta_\alpha \in H^2(\Gal(M/F), \Pic \Vbar)$ such that $\partial_F(\alpha) = \inf_{M/F}(\beta_\alpha)$. Hence, we get
\[
\partial_L(\alpha) = \res_{L/F}(\partial_F(\alpha)) = \res_{L/F}(\inf_{M/F}(\beta_\alpha)) = \inf_{ML/L}(\iota^{\ast}(\beta_\alpha)).
\]
Since $\inf_{ML/L}$ is injective and $\iota$ is an isomorphism, we get that 
$\partial_L(\alpha) = 0 \iff \iota^{\ast}(\beta_\alpha) = 0   \iff \beta_\alpha = 0.$
Since $\partial_F(\alpha) = \inf_{M/F}(\beta_\alpha)$, we thus get that $\partial_L(\alpha) = 0$ implies that $\partial_F(\alpha) = 0$; the converse implication also holds, since $\partial_L(\alpha) = \res_{L/F}(\partial_F(\alpha) )$. Hence, $\partial_L(\alpha) = 0 \iff \partial_F(\alpha) = 0$, which implies that 
\[ \ker(\partial_F: \Br \Vbar^{\Gamma_F} \to H^2(F, \Pic \Vbar))\{ \calP\} =  \ker(\partial_L: \Br \Vbar^{\Gamma_L} \to H^2(L, \Pic \Vbar))\{ \calP\}.\]
Taking the $\calP$-primary parts in \eqref{hochserre} yields the commutative diagram with exact rows
\[
\begin{tikzcd}[column sep=1.05em, row sep=1em]
0 \arrow[r]
  & H^1(F,\operatorname{Pic}(\overline V))\{\calP\}
      \arrow[r]
      \arrow[d,"\operatorname{res}_{L/F}","\sim"']
  & \bigl(\operatorname{Br}(V_F)/\operatorname{Br}_0(V_F)\bigr)\{\calP\}
      \arrow[r]
      \arrow[d,"\operatorname{res}_{L/F}"]
  & (\ker\partial_F)\{\calP\}
      \arrow[r]
      \arrow[d,"="', "\operatorname{res}_{L/F}"]
  & 0 \\
0 \arrow[r]
  & H^1(L,\operatorname{Pic}(\overline V))\{\calP\}
      \arrow[r]
  & \bigl(\operatorname{Br}(V_L)/\operatorname{Br}_0(V_L)\bigr)\{\calP\}
      \arrow[r]
  & (\ker\partial_L)\{\calP\}
      \arrow[r]
  & 0.
\end{tikzcd}
\]
Hence, by the snake lemma, $\res_{L/F}: \left(\Br(V)/\Br_0(V) \right)\{ \calP\} \xrightarrow{\sim} \left(\Br(V_L)/\Br_0(V_L) \right)\{\calP\}$ is an isomorphism, so we may take $M_{\calP} = M$, as required.
\end{proof}

\section{Reduction to $X_K$ for some finite $K/F$}\label{sec:3}
In this section, we implement the first part of the proof strategy outlined in the introduction.

\begin{prop} \label{prop1}
    Let $V$ be a smooth, projective, geometrically integral variety over a number field $F$. Assume that $\Br(V)/\Br_0(V)$ is finite. Let $N \geq 1$ and let  $u = ((u_{v,n})_{n \geq 1})_v \in \left(\prod_v \widehat{\CH_0'(V_{F_v})}\right)^{\Br}$. Then there is some $d \in \Z$ and some $z = (z_v)_v \in Z^d_{0, \Omega_F}(V)^{\Br}$ such that $[z_v]_N = u_{v, N}$ in $\CH'_0(V_{F_v})/N$ for all $v \in \Omega_F$.
\end{prop}

\begin{proof}
    Since $\Br(V)/\Br_0(V)$ is finite, let $\alpha_1, ..., \alpha_n \in \Br(V)$ be a complete set of representatives for $\Br(V)/\Br_0(V)$. Let $N' := \lcm(N, \ord(\alpha_1), ..., \ord(\alpha_n))$. Then by e.g. \cite[Prop 4.2 (1) $\Rightarrow$ (2)]{Bal} applied to the identity torsor $V \to V$ under the trivial group and to the modulus $N'$, we get by the orthogonality of $u$ to $\Br_0(V)$ an integer $d \in \Z$ and $z = (z_v) \in Z_{0, \Omega_F}^d(V)$ with $[z_v]_{N'} = u_{v, N'}$ in $\CH_0'(V_{F_v})/{N'}$ for all $v \in \Omega_F$; reducing modulo $N$ (which divides $N'$) gives $[z_v]_{N} = u_{v, N}$ in $\CH_0'(V_{F_v})/N$ for all $v \in \Omega_F$. For each $\alpha_i$, by construction (and since $\ord(\alpha_i) | N'$) we have that $\langle z, \alpha_i \rangle_{BM} = \langle u, \alpha_i \rangle_{BM} = 0$, implying that $z \in Z^d_{0, \Omega_F}(V)^{\Br}$ by reciprocity for the constant classes, as required. 
\end{proof}

The idea will be to use Proposition \ref{prop1} with $V=Y_F$, using the fact that $\Br(X_F)/\Br_0(X_F)$ is finite and the recent result \cite[Thm 4.5]{LLZ} identifying the Brauer group of $X_F$ modulo constants with that of the smooth projective model $Y_F$ of $\Sym^m_{X_F}$. For an appropriate choice of $N$ (depending among other things on $\# (\Br(X_F)/\Br_0(X_F))$), this allows us to do a first reduction of $u \in \left(\prod_v \widehat{\CH_0'(Y_{F_v})}\right)^{\Br}$ to an element $z \in Z_{0, \Omega_F}^d(Y_F)^{\Br}$ which coincides locally with $u$ at the modulo $N$ level of $\prod_v \widehat{\CH_0'(Y_{F_v})}$. 

The next reduction consists in passing from  $z \in Z_{0, \Omega_F}^d(Y_F)^{\Br}$ to an adelic point $(y_w)_w \in Y_L(\A_L)^{\Br(Y_L)\{\calP\}}$ for some extension $L/F$ and some set of primes $\calP$, for which we still retain good local control over finitely many places and modulo $N$.

\begin{prop} \label{prop3}
    Let $Y$ be a smooth, projective, geometrically integral variety over a number field $F$. Suppose that $\Br(Y)/\Br_0(Y)$ is finite. Fix a finite set $\calP$ of primes. 
    Let $S \subset \Omega_F$ be a finite set of places, let $d \in \Z$, and let $z = (z_v) \in Z^d_{0, \Omega_F}(Y)^{\Br}$. Fix a closed point $\tilde{y} \in Y$ and choose a complete set of representatives $\alpha_1, ..., \alpha_n \in \Br(Y) \{ \calP\}$ for $(\Br(Y)/\Br_0(Y))\{ \calP\}$. Finally, fix a positive integer $N$ divisible by $\lcm(\ord(\alpha_1), ..., \ord(\alpha_n))$. Then there exist a finite set of places $S' \subset \Omega_F$ containing $S$, an integer $q \in N \Z_{\geq 0}$, and a field extension $L/F$ with $[L:F] = d + q[F(\tilde{y}):F]=:r$, such that
    \begin{itemize}
        \item[(i)] for any $v \in S'$, there is an effective 0-cycle $c_v \in Z^r_{0}(Y_{F_v})$ with $c_v - z_v \in N Z_0(Y_{F_v})$;
        \item[(ii)] there is an adelic point $(y_w)_w \in Y_L(\A_L)^{\Br(Y_L)\{ \calP\}}$ such that $\sum_{w|v} \rho_{L_w/F_v, \ast}(y_w) = c_v$ in $Z_0(Y_{F_v})$ for all $v \in S'$, where $\rho_{L_w/F_v}: Y_{L_w} \to Y_{F_v}$ is the natural map.
    \end{itemize}
\end{prop}

\begin{proof} By Lemma \ref{lemsurj} applied to $V = Y$ and $\calP$, we have a finite Galois extension $M/F$ such that, for any finite extension $L/F$ linearly disjoint from $M$ over $F$, we have that the restriction map $\res_{L/F}: (\Br(Y)/\Br_0(Y))\{\calP\} \xrightarrow{\sim} (\Br(Y_L)/\Br_0(Y_L))\{\calP\}$ is an isomorphism. 
Let $S'$ be as in Lemma \ref{lem3} applied to $V= Y$, to $S$ and to $\alpha_1, ..., \alpha_n$. For $v \in S'$, write $z_v = z_v^+ - z_v^-$, for $z_v^\pm \in Z_0(Y_{F_v})$ effective. Let $D \geq 0$ be an integer large enough so that $D \geq \max_{v \in S'}(\deg(z_v^-))$ and $d + N [F(\tilde{y}):F] D > 0$. Let $q:= N D$. We define, writing $\tilde{y}$ also for its base change to $F_v$,
\[
c_v := z_v + N([F(\tilde{y}):F] z_v^- + (D - \deg(z_v^-)) \tilde{y}) = z_v^+ + (N[F(\tilde{y}):F]-1) z_v^- + N(D - \deg(z_v^-)) \tilde{y}.
\]
By definition, $c_v - z_v \in N Z_0(Y_{F_v})$, and by construction $c_v$ is effective and $\deg(c_v) = r$. This proves $(i)$.

For $(ii)$, \cite[Lemma 3.3]{Bal} applied to $Y$, to $M$, and to the effective 0-cycles $c_v$ for $v \in S'$ yields a finite extension $L/F$, linearly disjoint from $M$ over $F$ and with $[L:F] = r$, and local points $y_w \in Y(L_w)$ with $\sum_{w|v} \rho_{L_w/F_v, \ast}(y_w) = c_v$ for $v \in S'$. For $v \notin S'$, by our definition of $S'$ (coming from Lemma \ref{lem3}) we have local points in $Y(F_v)$, which we can extend to local points $y_w \in Y(L_w)$ for all $w | v$. Since $Y$ is proper, $(y_w)_w \in Y_L(\A_L)$. Then, for each $\alpha_i$, we have
\[
\sum_{w \in \Omega_L} \inv_w(\alpha_{i,L}(y_w)) = \sum_{v \in \Omega_F} \sum_{w|v} \inv_w(\alpha_{i,L}(y_w)) = \sum_{v \in S'} \inv_v(\alpha_i(c_v)) = \sum_{v \in S'} \inv_v(\alpha_i(z_v)) = 0,
\]
where in the second equality from the left we have used $\sum_{w|v} \rho_{L_w/F_v, \ast}(y_w) = c_v$, and where in the third equality we have used $N \alpha_i = 0$ and $c_v - z_v \in N Z_0(Y_{F_v})$. Hence, $(y_w)_w \in Y_L(\A_L)^{\res_{L/F}(\Br(Y)\{\calP\})}$. But, since $L/F$ is linearly disjoint from $M$ over $F$, by construction of $M$ we have that $\res_{L/F}: (\Br(Y)/\Br_0(Y))\{\calP\} \to  (\Br(Y_L)/\Br_0(Y_L))\{ \calP\}$ is surjective. Hence, by reciprocity for constant classes, $(y_w)_w \in Y_L(\A_L)^{\Br(Y_L)\{\calP\}}$, as required. 
\end{proof}

We now make a further reduction, from $(y_w)_w \in Y_L(\A_L)^{\Br(Y_L)\{\calP\}}$ to some $(x_\nu)_\nu \in X_K(\A_K)^{\Br(X_K)\{\calP\}}$, for some $K/L$ with $[K:L] = m$ and such that we still have good local control over finitely many places and at a fixed level modulo $N$ in the completed Chow group, exploiting the fact that $Y_L$ is birational to $\Sym^m_{X_L}$ and \cite[Thm 4.5]{LLZ}. 
Before we can state the result for this further reduction, we need to establish some notation, following \cite[\S 4]{LLZ}. Fix $X$, $m$, and $Y$ as in the statement of Theorem \ref{mainthm}. 
In what follows, we may assume that $\dim X\geq 1$, since Theorem \ref{mainthm} is immediate when $\dim X=0$; in particular, the locus of pairwise distinct points in $X^m$ is nonempty.
We let 
$\Delta_X^m := \bigcup_{i<j} \{ x_i = x_j\} \subseteq X^m$
and $\Sym^{m, o}_X := (X^m - \Delta_X^m)/S_m$. For $1 \leq i \leq m$ we let $H_i:=\{ \sigma \in S_m: \sigma(i)=i\}$. Then we have an isomorphism
\[ X^m/H_i \xrightarrow{\sim} X \times \Sym_X^{m-1}\]
given by $[(x_1, ..., x_m)] \mapsto (x_i, [(x_j)_{j \neq i}])$, with the convention that $\Sym^0_X = \Spec k$. We then get the diagram as in \cite[\S4.1]{LLZ}
\[ X \xleftarrow{pr_1} (X^m - \Delta^m_X)/H_1 \xrightarrow{\xi} \Sym_X^{m, o},\]
with $\xi$ finite étale of degree $[S_m: H_1] = m$ (since the action of $S_m$ on $X^m - \Delta^m_X$ is free). We fix a dense open $U \subset \Sym_X^{m,o}$ which we identify with an open of $Y$ using the birational map $\Sym^m_X \dashedrightarrow Y$. As in \cite[\S5.1]{LLZ}, we get, for any field extension $L/k$, a bijection
\[
\Lambda_L: \Sym_X^{m, o}(L) \xrightarrow{\sim} Z_0^{m, \sep, \eff}(X_L)
\]
given by $p \mapsto pr_{1, L, \ast} (\xi_L^\ast(p))$, where $Z_0^{m, \sep, \eff}(X_L)$ is the set of reduced effective 0-cycles of degree $m$ on $X_L$.
Using \cite[Thm 4.5]{LLZ}, we get the following isomorphism between the Brauer groups of $X$ and of $Y$ modulo constants. 

\begin{lemma}\label{llz} Retain the notation $X$, $m$, $Y$ and $U$ above, with $\dim X \geq 1$. Assume that $\Pic \Xbar$ is torsion-free as a $\Z$-module. Let $L/k$ be a finite extension. Then
\begin{itemize}
    \item[(i)] the map $\lambda_{unr, L} : \Br(X_L) \to \Br(Y_L)$ as in \cite[\S4.1]{LLZ} restricts on $U_L$ to $\xi_{L, \ast} pr_{1,L}^\ast$, and it induces an isomorphism
    $ \lambda_L : \Br(X_L)/\Br_0(X_L) \xrightarrow{\sim} \Br(Y_L)/\Br_0(Y_L);$
    \item[(ii)] for any finite extension $K/L$ and $\alpha \in \Br(X_L)$, we have that $(\lambda_{unr, L}(\alpha))_K = \lambda_{unr, K}(\alpha_K)$ in $\Br(Y_K)$. For every extension $K/L$ and $y \in U(K)$ we have
    \[
    (\lambda_{unr, L}(\alpha))_K(y) = \sum_{y' \in \supp(\Lambda_K(y))} \cores_{K(y')/K}(\alpha_K(y')) = \alpha_K(\Lambda_K(y)) \in \Br(K).
    \]
\end{itemize}
    
\end{lemma}
\begin{proof}
    (i) This is \cite[Thm 4.5]{LLZ}.
    
    (ii) This follows from the proof of \cite[Thm 5.2(a)]{LLZ}.
\end{proof}

\begin{prop} \label{prop1_2} We retain the notation right before Lemma \ref{llz}. Assume that $\Pic \Xbar$ is torsion-free as a $\Z$-module. Let $L/k$ be a finite extension and assume that $\Br(X_L)/\Br_0(X_L)$ is finite. Fix a finite set $\calP$ of primes. Let $n \geq 1$, let $S \subset \Omega_L$ be a finite set of places, and let $(y_w)_w \in Y_L(\A_L)^{\Br(Y_L)\{\calP\}}$. 
    Then there exist a finite extension $K/L$ of degree $m$, an adelic point $(x_\nu)_\nu \in X_K(\A_K)^{\Br(X_K)\{\calP\}}$,  and local points $y'_w \in U(L_w)$ for all $w \in S$ such that
    \begin{itemize}
        \item[(i)] $[y'_w]_n = [y_w]_n$ in $\CH_0(Y_{L_w})/n$ for $w \in S$;
        \item[(ii)] for all $w \in S$, there is an $L_w$-algebra isomorphism
        \[
        \prod_{s \in \supp(\Lambda_{L_w}(y'_w))} L_w(s) \xrightarrow{ \sim} K \otimes_L L_w = \prod_{\nu | w} K_\nu.
        \]  
    In particular, for each $\nu |w$, let $s_\nu$ be the corresponding closed point and let $\iota_\nu: L_w(s_\nu) \to K_\nu$ be the induced isomorphism. We then have that the local points $x_\nu$ correspond to the composite $ s_\nu \circ \Spec(\iota_\nu) : \Spec K_\nu \to X_{L_w},$
    i.e. we have the property that
    $
    \sum_{\nu | w} (\rho_{\nu/w})_{\ast}(x_\nu) = \Lambda_{L_w}(y'_w) \in Z_0(X_{L_w}),
    $
    where $\rho_{\nu/w}: X_{K_\nu} \to X_{L_w}$ is the natural map.
     \end{itemize}
\end{prop}

\begin{proof}
    (i) By Lemma \ref{lemsurj} applied to $V= X_L$ and $\calP$, we have a finite Galois extension $M/L$ such that, for any finite extension $K/L$ linearly disjoint from $M$ over $L$, we have that the restriction map $\res_{K/L}: (\Br(X_L)/\Br_0(X_L))\{\calP\} \xrightarrow{\sim} (\Br(X_K)/\Br_0(X_K))\{\calP\}$ is an isomorphism. 
    Let $\alpha_1, ..., \alpha_r \in \Br(X_L)\{\calP\}$ be a complete transversal for $(\Br(X_L)/\Br_0(X_L))\{\calP\}$ and, for all $i = 1, ..., r$, let $\beta_i:= \lambda_{unr, L}(\alpha_i) \in \Br(Y_L)$, where $\lambda_{unr, L}: \Br(X_L) \to \Br(Y_L)$ is the map as in Lemma \ref{llz}(i). Let $N:= \lcm(n, \ord{\beta_1}, ..., \ord{\beta_r})$. By Lemma \ref{lem3} applied first to $X_L$ and the $\alpha_i$'s and then to $Y_L$ and the $\beta_i$'s, we get a finite set of places $S' \subset \Omega_L$ containing $S$ and all the infinite places such that, for all $w \notin S'$, we have that $X(L_w) \neq \emptyset$ and that the evaluation on points over finite extensions of $L_w$ is 0 for all the $\alpha_i$'s and the $\beta_i$'s on their respective varieties. For $w \in S'$, by smoothness we have that $U(L_w)$ is dense in $Y(L_w)$. Since by \cite[Lemme 1.8]{Wit} the map $Y(L_w) \to \CH_0(Y_{L_w})/N$ is locally constant, we get $y'_w \in U(L_w)$ with $[y'_w]_N = [y_w]_N$ for all $w \in S'$. Reducing modulo $n | N$ yields (i). Moreover, since $\ord(\beta_i) | N$ for all $i=1, ..., r$, we have that $\beta_i(y'_w) = \beta_i(y_w)$ in $\Br(L_w)$ for all $w \in S'$. Hence, $\sum_{w \in \Omega_L} \inv_w (\beta_i(y_w)) = \sum_{w \in S'} \inv_w (\beta_i(y'_w)) = 0$ for all $i=1, ..., r$,  since $(y_w) \in Y_L(\A_L)^{\Br(Y_L)\{\calP\}}$. 

For (ii), let $w \in S'$. Then $\prod_{s \in \supp(\Lambda_{L_w}(y'_w))} L_w(s) $ has dimension $m$ over $L_w$. By e.g. the proof of \cite[Lemma 3.3]{Bal}, we get one degree-$m$ field $K/L$ linearly disjoint from $M$ with, for each $w \in S'$, an $L_w$-algebra isomorphism
        $
        \prod_{s \in \supp(\Lambda_{L_w}(y'_w))} L_w(s) \xrightarrow{ \sim} K \otimes_L L_w = \prod_{\nu | w} K_\nu.
        $
Take $x_\nu = s_\nu \circ \Spec(\iota_\nu)$. Then proper pushforward gives $(\rho_{\nu/w})_\ast(x_\nu) = s_\nu$, and thus $\sum_{\nu | w} (\rho_{\nu/w})_{\ast}(x_\nu) = \Lambda_{L_w}(y'_w) \in Z_0(X_{L_w})$.
For $w \notin S'$, let $x'_w \in X(L_w)$ and let $x_\nu:=(x'_w)_{K_\nu}$ for all $\nu | w$. By properness of $X$, we get an adelic point $(x_\nu)_{\nu \in \Omega_K} \in X_K(\A_K)$. 

Finally, we show that $(x_\nu)_{\nu \in \Omega_K} \in X_K(\A_K)^{\Br(X_K)\{\calP\}}$. Let $w \in S'$. Lemma \ref{llz}(ii) and the isomorphisms $L_w(s_\nu) \cong K_\nu$ yield, for each $\alpha_i$, 
\[
\sum_{\nu | w} \cores_{K_\nu/L_w}((\alpha_i)_{K_\nu}(x_\nu)) = (\alpha_i)_{L_w}(\Lambda_{L_w}(y'_w)) = (\beta_i)_{L_w}(y'_w).
\]
Since $\inv_w \cores_{K_\nu/L_w} = \inv_\nu$ and since evaluation is 0 outside of $S'$ by construction, we have that
\[
\sum_{\nu \in \Omega_K} \inv_\nu((\alpha_i)_{K_\nu}(x_\nu)) = \sum_{w \in S'} \inv_w ((\beta_i)_{L_w}(y'_w)) = \sum_{w \in S'} \inv_w ((\beta_i)_{L_w}(y_w)) = \sum_{w \in \Omega_L} \inv_w ((\beta_i)_{L_w}(y_w)) = 0,
\]
since $(y_w) \in Y_{L}(\A_L)^{\Br(Y_L)\{\calP\}}$. Hence, $(x_\nu)_\nu \in X_K(\A_K)^{\res_{K/L}(\Br(X_L)\{\calP\})}$. Since by construction of $M$ we have that $\res_{K/L} : (\Br(X_L)/\Br_0(X_L))\{\calP\} \to (\Br(X_K)/\Br_0(X_K))\{\calP\}$ is an isomorphism, we have that $(x_\nu)_\nu \in X_K(\A_K)^{\Br(X_K)\{\calP\}}$, as required.
\end{proof}

Finally, exploiting the assumption that Conjecture (E) holds for $X_K$, from $(x_\nu)_\nu \in X_K(\A_K)^{\Br(X_K)\{\calP\}}$ we can obtain, when $\calP$ contains the primes dividing the product of $N$ and the degree of a fixed closed point on $X$, a global element in $\CH_0(X_K)$ of degree $1$ with the same local image as $x_\nu$ in $\CH_0(X_{K_\nu})/N$.

\begin{lemma} \label{lem4}
    Let $V$ be a smooth, projective, geometrically integral variety over a number field $F$. Assume that Conjecture (E) holds for $V$ over $F$ and that $\Br(V)/\Br_0(V)$ is finite. Fix $c \in \CH_0(V)$ with $\deg(c) > 0$. Let $N \geq 1$ and let $\calP$ be a finite set of primes containing all primes dividing $N \deg(c)$.     
    Then, for any $(x_v)_v \in V(\A_F)^{\Br(V)\{\calP\}}$, there exists some global $\tilde{x} \in \CH_0(V)$ with $\deg(\tilde{x}) = 1$ and $[(\tilde{x})_{F_v}]_N = [x_v]_N$ in $\CH_0(V_{F_v})/N$ for $v \in \Omega_F$.
\end{lemma}

\begin{proof} Let $e$ be the exponent of $\bigoplus_{p \notin \calP} (\Br V/\Br_0(V))\{p\}$, where we take $e=1$ if this group is trivial. Since $\gcd(e, N \deg(c)) = 1$, we can choose some $s \in \Z$ with $s \equiv 1 \bmod N \deg(c)$ and $e | s$. For each $v \in \Omega_F$, let $z_v:= s [x_v] - \frac{s-1}{\deg(c)}c_{F_v} \in \CH_0(V_{F_v})$. Then $\deg(z_v) = 1$ and $z_v - [x_v] \in N \CH_0(V_{F_v})$. Since $c$ is a global class, we have that $\langle (z_v)_v, \alpha \rangle_{BM} = \langle ([x_v])_v, s \alpha \rangle_{BM}$ for all $\alpha \in \Br V$. If $\alpha \in \Br V \{\calP\}$, then $\langle ([x_v])_v, s \alpha \rangle_{BM} = 0$ by our assumptions on $(x_v)_v$. If $\alpha$ has order coprime to every prime in $\calP$, then $s \alpha \in \Br_0(V)$, and so $\langle ([x_v])_v, s \alpha \rangle_{BM} = 0$ by reciprocity. Hence, either way (using the fact that we can write the Brauer group as the direct sum of its $\calP$-primary part and its coprime-to-$\calP$-primary part), we have that $\langle (z_v)_v, \alpha \rangle_{BM} =0$ for all $\alpha \in \Br V$, i.e. $(z_v)_v$ is orthogonal to $\Br V$.

    By  \cite[Rem 1.1(ii)]{Wit}, we have an exact sequence
    \[ \widehat{A_0(V)} \to \prod_{v \in \Omega_F} \widehat{A_0(V_{F_v})} \to \Hom(\Br(V), \Q/\Z),\]
    where $A_0(-)$ denotes the degree 0 part of the Chow group. Moreover, by \cite[Rem 1.1(iii)]{Wit} applied to $(z_v)_v$ (which is orthogonal to $\Br V$ and has degree 1),  there is some $\tilde{x}_0 \in \CH_0(V)$ with $\deg(\tilde{x}_0) = 1$. Hence,  we have that $(z_v-(\tilde{x}_0)_{F_v})_v \in \ker\left( \prod_{v \in \Omega_F} \widehat{A_0(V_{F_v})} \to \Hom(\Br(V), \Q/\Z)\right )$, and thus is the image of some $a \in \widehat{A_0(V)}$. Let $a' \in A_0(V)$ represent $a$ at the modulo $N$ level in $A_0(V)/N$. Let $\tilde{x}:= \tilde{x}_0 + a' \in \CH_0(V)$. Then $\deg(\tilde{x}) = 1$ and $[(\tilde{x})_{F_v}]_N = [z_v]_N = [x_v]_N \in \CH_0(V_{F_v})/N$ for all $v \in \Omega_F$, as required.
\end{proof}

\section{The Weil transfer map and constructing a global class for $Y_F$} \label{sec:weil}
In this section, we start the reduction from the global element $\tilde{x} \in CH_0(X_K)$ of degree 1 back to a global element for $Y_L$, passing through the Weil restriction $\mathfrak{R}_{K/L}(X_K)$ and using the canonical map $h_L: \mathfrak{R}_{K/L}(X_K) \to \Sym_{X_L}^m$. We note that, after scalar extension to an algebraic closure $\overline{L}$ of $L$, the map $h_L$ becomes geometrically the quotient $X_{\overline{L}}^m \to \Sym_{X_{\overline{L}}}^m$, with the factors indexed by the $L$-embeddings $K \hookrightarrow \overline{L}$. An important tool that we will use is Karpenko's \emph{Weil transfer} $\textrm{\normalfont Weil}_{K/L}: \CH_0(X_K) \to \CH_0(\mathfrak R_{K/L}(X_K))$ \cite[Def 2.2 and Cor 3.3]{Kar}, which retains a lot of the structure that we will need to reconstruct a global element in the completed Chow group of $Y$. We start by recording here some of the main properties of this Weil transfer map.

\begin{lemma} \label{lemweil} Let $L$ be a field of characteristic 0, and let $K/L$ be a finite extension of degree $m$. Let $V$ be a smooth, projective, geometrically integral variety over $K$. Then
\begin{itemize}
    \item[(i)] there is a map of sets $\textrm{\normalfont Weil}_{K/L}: \CH_0(V) \to \CH_0(\mathfrak R_{K/L}(V))$;
    \item[(ii)] for $x \in \CH_0(V)$, we have $\deg(\textrm{\normalfont Weil}_{K/L}(x)) = (\deg(x))^m$;
    \item[(iii)] for $x, x' \in \CH_0(V)$ and $N \geq 1$, we have $\textrm{\normalfont Weil}_{K/L}(x + Nx') - \textrm{\normalfont Weil}_{K/L}(x) \in  N \CH_0(\mathfrak R_{K/L}(V))$;
    \item[(iv)] for any extension $K'/L$ and for any $x \in \CH_0(V)$, if $K \otimes_L K' = \prod_{i=1}^s K_i$, then we have
    \[
    (\textrm{\normalfont Weil}_{K/L}(x))_{K'} = \bigwedge_{i=1}^s \textrm{\normalfont Weil}_{K_i/K'}(x_{K_i})
    \]
    in $\CH_0\left(\prod_{i=1}^s \mathfrak R_{K_i/K'}(V_{K_i})\right) = \CH_0\left(\mathfrak R_{K/L}(V)_{K'}\right)$, where $\bigwedge$ denotes the exterior product, and where we have used the natural maps $K \to K \otimes_L K' \to K_i$.
\end{itemize}
    
\end{lemma}
\begin{proof}
    (i) Let $F/L$ be a finite Galois extension splitting $K/L$. For $z \in Z_0(V)$ and $\sigma \in \Hom_L(K, F)$ we write $z^\sigma \in Z_0(V \times_{K,\sigma} F)$ for its pullback.  
    In \cite[Lemma 2.1, Def 2.2, Cor 3.3]{Kar}, Karpenko defines the Weil transfer on 0-cycles by the identity
    $(\textrm{\normalfont Weil}_{K/L}(z))_F = \bigwedge_{\sigma \in \Hom_L(K, F)} z^\sigma$. He then shows that the exterior product is Galois invariant and descends uniquely on 0-cycles, and that the map is compatible with rational equivalence, and thus descends to a map of sets on Chow groups. 

    (ii) This is immediate by definition, since  $\deg(\bigwedge_{\sigma} z^\sigma) = \prod_{\sigma} \deg(z^\sigma)$, and the $m$ factors $z^\sigma$ all have the same degree. In particular, $\textrm{\normalfont Weil}_{K/L}$ preserves degree 1 elements.

    (iii) Let $x, x' \in \CH_0(V)$ and let $y, y' \in Z_0(V)$ represent $x, x'$, respectively. Since the exterior product is multilinear, we get
    \[
    \bigwedge_{\sigma \in \Hom_L(K, F)} (y^\sigma + N(y')^\sigma) - \bigwedge_{\sigma \in \Hom_L(K, F)} y^\sigma \in N Z_0(\mathfrak R_{K/L}(V)_{F}).
    \]
    Both products are $\Gal(F/L)$-invariant; moreover, since $Z_0(\mathfrak R_{K/L}(V)_{F})$ is free abelian, their difference divided by $N$ is a unique (integral) 0-cycle also Galois invariant, and hence, by \cite[Lemma 2.1]{Kar}, it descends to some $c \in Z_0(\mathfrak R_{K/L}(V))$. The difference of the two transfer 0-cycles over $L$ is $Nc$, and passing to the Chow classes proves $(iii)$.

    (iv)  Fix an $L$-embedding $F \hookrightarrow \overline{K'}$ and let $F':= F K' \subset \overline{K'}$. Then $F'/K'$ is finite Galois, and $\Hom_L(K, F') = \coprod_{i=1}^s \Hom_{K'}(K_i, F')$. Let $y \in Z_0(V)$ represent $x \in \CH_0(V)$. Then, by $(i)$ over $F'$, we have that the pullback of $\textrm{\normalfont Weil}_{K/L}(y)$ is the exterior product of $y^\sigma$ for $\sigma \in \Hom_L(K, F')$. If we group the factors in the product according to the disjoint union above, we get the pullback of $\bigwedge_{i=1}^s \textrm{\normalfont Weil}_{K_i/K'}(y_{K_i})$. By \cite[Lemma 2.1]{Kar}, the pullback from $K'$ to $F'$ is injective on 0-cycles, implying that the 0-cycles agree over $K'$, and thus their Chow classes also agree, as required for $(iv)$.
\end{proof}

We can now use the Weil transfer to go from a global element for $X_K$ to a global element for $Y_L$.

\begin{prop} \label{prop4} Retain the notation and assumptions as in Theorem \ref{mainthm}. Fix a closed point $x_0 \in X$, let $N \geq 1$, and let $\calP$ be a finite set of primes containing the primes dividing $N \deg(x_0)$. 
Then, for any finite extension $L/k$, for any $(y_w)_w \in Y_L(\A_L)^{\Br(Y_L)\{\calP\}}$, and for any finite set of places $S \subset \Omega_L$, there is some $\tilde{y} \in \CH_0(Y_L)$ with $\deg(\tilde{y}) = 1$ and $[(\tilde{y})_{L_w}]_N = [y_w]_N$ in $\CH_0(Y_{L_w})/N$ for all $w \in S$.    
\end{prop}

\begin{proof} If $\dim X = 0$, geometric integrality implies that $X = \Spec k$, and so its symmetric power and the smooth
    projective model $Y$ birational to it are also $\Spec k$. Then the class of the unique $L$-point of $Y_L$ has degree 1 and
    satisfies all the required congruences in the statement of the proposition. Hence, in what follows, we may assume that $\dim X \geq 1$.
    Since $\Br_1(X)/\Br_0(X)$ is finite, we have by Lemma \ref{lem1}(i) that $\Pic\Xbar$ is torsion-free. Then Proposition \ref{prop1_2} applied over $L$ with the same set $\calP$ yields a finite extension $K/L$ of degree $m$, an adelic point $(x_\nu)_\nu \in X_K(\A_K)^{\Br(X_K)\{\calP\}}$, and local points $y'_w \in U(L_w)$ for $w \in S$, where $U$ is the common open dense set of $Y$ and $\Sym_X^{m,o}$ fixed in Section 3, such that $\sum_{\nu | w} (\rho_{\nu/w})_{\ast}(x_\nu) = \Lambda_{L_w}(y'_w) \in Z_0(X_{L_w})$ and $[y'_w]_N = [y_w]_N \in \CH_0(Y_{L_w})/N$. 
    The pullback $[x_0]_K \in \CH_0(X_K)$ has degree $\deg(x_0)$. Applying Lemma \ref{lem4} to $X_K$,  $(x_\nu)_\nu$, $[x_0]_K$, $N$, and $\calP$ yields a global $\tilde{x} \in \CH_0(X_K)$ with $\deg(\tilde{x}) = 1$ and $[(\tilde{x})_{K_\nu}]_N = [x_\nu]_N$ in $\CH_0(X_{K_\nu})/N$ for every $\nu | w$ and $w \in S$.

    Let $h_L : \mathfrak R_{K/L}(X_K) \to \Sym^m_{X_L}$ be the canonical map, and let $\Gamma$ be the closure in $\mathfrak R_{K/L}(X_K) \times_L Y_L$ of the graph $(\id, h_L): h_L^{-1}(U_L) \to h_L^{-1}(U_L) \times_{L} U_L \subseteq \mathfrak R_{K/L}(X_K) \times_{L} Y_L$. If $\pi_1$ and $\pi_2$ denote the two projections from $\mathfrak R_{K/L}(X_K) \times_L Y_L$, then the graph action 
    \[
    \Gamma_\ast : \CH_0(\mathfrak R_{K/L}(X_K)) \to \CH_0(Y_L)
    \]
    is given by $x \mapsto \pi_{2, \ast}([\Gamma] \cdot \pi_1^\ast(x))$, and it commutes with base change and preserves degrees. Let $\tilde{y} := \Gamma_\ast(\textrm{\normalfont Weil}_{K/L}(\tilde{x})) \in \CH_0(Y_L)$. Then, by Lemma \ref{lemweil}(ii), $\deg(\tilde{y}) = (\deg(\tilde{x}))^m = 1$ since $\deg(\tilde{x}) = 1$. 

    Let $w \in S$. By the properties of the Weil restriction, we have that the tuple $(x_{\nu})_{\nu|w}$ corresponds to a point  $t_w \in \mathfrak R_{K/L}(X_K) (L_w)$. Its image $h_L(t_w)$ represents the effective 0-cycle $\sum_{\nu | w} (\rho_{\nu/w})_\ast(x_\nu) = \Lambda_{L_w}(y'_w)$. Hence, $t_w \in h_L^{-1}(U_L)(L_w)$ and $h_L(t_w) = y'_w$. By Lemma \ref{lemweil}(iii),(iv) we then have
    \[
    (\textrm{\normalfont Weil}_{K/L}(\tilde{x}))_{L_w} = \bigwedge_{\nu | w} \textrm{\normalfont Weil}_{K_\nu/L_w}((\tilde{x})_{K_\nu}) \equiv \bigwedge_{\nu | w} \textrm{\normalfont Weil}_{K_\nu/L_w}([x_\nu]) = [t_w] \pmod{N \CH_0((\mathfrak R_{K/L}(X_K))_{L_w})},
    \]
    since the transfer of a $K_\nu$-rational point is the class of the corresponding $L_w$-rational point on its Weil restriction by \cite[Lemma 2.4]{Kar}. 
    Then 
    \[ [(\tilde{y})_{L_w}]_N = [(\Gamma_{L_w})_\ast[t_w]]_N = [h_L(t_w)]_N = [y'_w]_N = [y_w]_N \in \CH_0(Y_{L_w})/N,
    \]
    where the last equality is by Proposition \ref{prop1_2}(i), as required.
\end{proof}

Now that we have a global class $\tilde{y} \in \CH_0(Y_L)$ with $\deg(\tilde{y}) = 1$, we push it forward over $L/F$ to get a global class in $\CH_0(Y_F)$.

\begin{prop} \label{prop2}
    Let $V$ be a smooth, projective, geometrically integral variety over a number field $F$. Assume that $\Br(V)/\Br_0(V)$ is finite.
    Suppose that, for any $n \geq 1$, there exists a finite set $\calP$ of primes containing the primes dividing $n$, such that the following holds for any finite extension $L/F$, for any finite set of places $S \subset \Omega_F$, and for any $(y_w)_w \in V_L(\A_L)^{\Br(V_L)\{\calP\}}$:  there is some $\tilde{y} \in \CH_0(V_L)$ with $\deg(\tilde{y}) = 1$ and $[(\tilde{y})_{L_w}]_n = [y_w]_n$ in $\CH_0(V_{L_w})/n$ for all $w \in S_L$, where $S_L$ denotes the set of places of $L$ above the places in $S$. 
    Then, for any $d \in \Z$, any $n \geq 1$, any finite set of places $S \subset \Omega_F$, and any $z = (z_v)_v \in Z_{0, \Omega_F}^d(V)^{\Br}$, there is some $y' \in \CH_0(V)$ such that $\deg(y') = d$ and $[(y')_{F_v}]_n = [z_v]_n$ in $\CH_0(V_{F_v})/n$ for all $v \in S$. 
\end{prop}

\begin{proof} Fix $d \in \Z$,  $z = (z_v)_v \in Z_{0, \Omega_F}^d(V)^{\Br}$, $S \subset \Omega_F$ finite, and $n \geq 1$.
  Let $y_0 \in V$ be a closed point. Fix $\calP$ to be a finite set of primes containing the primes dividing $n$ as supplied by the hypothesis in the statement of the proposition. Let $\alpha_1, ..., \alpha_s \in \Br(V)\{\calP\}$ be a complete transversal for $(\Br(V)/\Br_0(V))\{\calP\}$, and let $N := \lcm(n, \ord(\alpha_1), ..., \ord(\alpha_s))$. 
  By Proposition \ref{prop3} applied with $\calP$ and $N$, there is an integer $q \in N \Z_{\geq 0}$, a field extension $L/F$ with $[L:F] = d + q [F(y_0):F]$, effective $c_v \in Z_0(V_{F_v})$ for $v \in S$ with $c_v - z_v \in N Z_0(V_{F_v})$ for $v \in S$, and $(y_w)_w \in V_L(\A_L)^{\Br(V_L)\{\calP\}}$ with $\sum_{w|v}\rho_{L_w/F_v, \ast}(y_w) = c_v \in Z_0(V_{F_v})$ for $v \in S$. By assumption, there is some $\tilde{y} \in \CH_0(V_L)$ with $\deg(\tilde{y}) = 1$ and $[(\tilde{y})_{L_w}]_n = [y_w]_n$ in $\CH_0(V_{L_w})/n$ for all $w \in S_L$. Let $\rho_{L/F}: V_L \to V$ be the natural map, and let
  $
  y' := \rho_{L/F, \ast}(\tilde{y}) - q[y_0] \in \CH_0(V).
  $
  Then $\deg(y') = [L:F] \deg(\tilde{y}) - q [F(y_0): F] = d$. For $v \in S$, we have that proper pushforward commutes with flat base change $F \hookrightarrow F_v$. Let $\rho_{L_w/F_v}: V_{L_w} \to V_{F_v}$ be the natural map. Then, for $v \in S$, we have
  \[
  [(y')_{F_v}]_n = \left(\sum_{w|v} \rho_{L_w/F_v, \ast}([(\tilde{y})_{L_w}]_n)\right) - q[(y_0)_{F_v}]_n = \sum_{w|v} \rho_{L_w/F_v, \ast}([y_w]_n) = [c_v]_n = [z_v]_n \in \CH_0(V_{F_v})/n,
  \]
  where we have used that $n | N$, $N | q$, and $c_v - z_v \in NZ_0(V_{F_v})$.
\end{proof}

Finally, while Proposition \ref{prop2} gives a global class with prescribed residues for a fixed modulus, we need to obtain a completed global class in $\widehat{CH_0(Y_F)}$ by making sure that the various modulus levels are compatible. We believe that the following proposition could be of independent interest.

\begin{prop} \label{prop5}
    Let $V$ be a smooth, projective, geometrically integral variety over a number field $F$. Suppose that $\Br(V)/\Br_0(V)$ is finite, and that, for any $d \in \Z$, any $n \geq 1$, any finite $S \subset \Omega_F$, and any $z = (z_v) \in Z_{0, \Omega_F}^d(V)^{\Br}$, there is a $y \in \CH_0(V)$ such that $\deg(y) = d$ and $[(y)_{F_v}]_n = [z_v]_n$ in $\CH'_0(V_{F_v})/n$ for all $v \in S$. Then for all
    $u = ((u_{v,n})_{n \geq 1})_{v \in \Omega_F} \in \left( \prod_{v \in \Omega_F} \widehat{\CH_0'(V_{F_v})} \right)^{\Br}$ there is some $\tilde{u} \in \widehat{\CH_0(V)}$ such that $[(\tilde{u})_{F_v}]_n = u_{v,n}$ for all $n \geq 1$ and all $v \in \Omega_F$, i.e. $u \in \im \left( \widehat{\CH_0(V)} \to  \prod_{v \in \Omega_F} \widehat{\CH_0'(V_{F_v})}\right)$.
\end{prop}

\begin{proof}
    Fix $n \geq 1$, let $e:=\#(\Br(V)/\Br_0(V))$ and let $N:=2 ne$. We first want to match $u$ at the modulo $N$ level for all places $v \in \Omega_F$.  By Proposition \ref{prop1} there is some $d \in \Z$ and some $z = (z_v)_v \in Z^d_{0, \Omega_F}(V)^{\Br}$ such that $[z_v]_N = u_{v, N}$ in $\CH'_0(V_{F_v})/N$ for all $v \in \Omega_F$. Let $S \subset \Omega_F$ be as in Lemma \ref{lem1}(ii), so that the degree mod $N$ map $\CH_0(V_{F_v})/N \to \Z/N$ is an isomorphism for all $v \notin S$. Then by assumption there is some $y \in \CH_0(V)$ such that $\deg(y) = d$ and $[(y)_{F_v}]_N = [z_v]_N = u_{v, N}$ in $\CH'_0(V_{F_v})/N$ for all $v \in S$. 
    Now let $v \notin S$. Since $S$ contains all the infinite places, $v$ is finite and so $\CH'_0(V_{F_v}) = \CH_0(V_{F_v})$. Since $\deg((y)_{F_v}) = d = \deg(z_v)$ and since the degree mod $N$ map $\CH_0(V_{F_v})/N \to \Z/N$ is an isomorphism (and, in particular, injective), this forces $[(y)_{F_v}]_N = [z_v]_N = u_{v, N}$ in $\CH'_0(V_{F_v})/N$ for all $v \notin S$ as well. Hence, for all $v \in \Omega_F$, we have $[(y)_{F_v}]_N = [z_v]_N = u_{v, N}$ in $\CH'_0(V_{F_v})/N$.
    
    Next, since we want to repeat this approximation at different compatible moduli levels $n$, we want to find some $y \in \CH_0(V)$ and some $\xi \in \ker\left( \prod_{v \in \Omega_F} \widehat{\CH_0'(V_{F_v})} \to \Hom(\Br(V), \Q/\Z) \right) $ such that $((y)_{F_v})_v - u = n \xi$, i.e. the ``error'' in the approximation divided by $n$ is orthogonal to $\Br(V)$. Since for any abelian group $A$ and any $n \geq 1$ we have that $\ker(\widehat{A} \to A/n) = n \widehat{A}$ (see e.g. the proof of \cite[Lemme 1.10]{Wit}), we have that $(y)_{F_v} - u_v \in \ker(\widehat{\CH_0'(V_{F_v})} \to \CH_0'(V_{F_v})/N) =  N  \widehat{\CH_0'(V_{F_v})}$. Hence, there is some $\tau_v \in \widehat{\CH_0'(V_{F_v})}$ such that $(y)_{F_v} - u_v = N \tau_v$. It follows that $N (\tau_v)_v = ((y)_{F_v})_v - u \in \prod_{v \in \Omega_F} \widehat{\CH_0'(V_{F_v})}$.
    Moreover, for each $\alpha \in \Br(V)$ we have
    \begin{equation}\label{eq1}
    \alpha(N (\tau_v)_v) = \alpha(((y)_{F_v})_v) - \alpha(u) = 0 - 0 = 0 \in \Q/\Z,
    \end{equation}
    where we have used that $u$ is orthogonal to $\Br(V)$ and that $y$ is global and so it evaluates to 0. 
    Since \eqref{eq1} holds for any $\alpha \in \Br(V)$, it holds in particular for $\Br_0(V)$. Hence, by Lemma \ref{lem2}, there is some $\delta \in \widehat{\Z}$ such that, for $v$ finite, $(\deg(N\tau_{v,t}) \bmod t)_{t \geq 1} = \delta$ and, for $v$ real, $\deg(N \tau_{v,2}) \bmod 2 = \delta \bmod 2$. Fix a finite place $v'$ and let $\delta':= (\deg(\tau_{v',t}) \bmod t)_{t \geq 1} \in \widehat{\Z}$. Then for any finite $v$, we have that $N((\deg(\tau_{v,t}) \bmod t)_{t \geq 1} - \delta') = \delta - \delta = 0 \in \widehat{\Z} = \prod_{p \textrm{ prime}} \Z_p$. Since the $\Z_p$'s are integral domains and since $N \neq 0$ in each $\Z_p$, we have that  $(\deg(\tau_{v,t}) \bmod t)_{t \geq 1} = \delta'$ for any finite place $v$. (We note that since $N$ is even, the analogous equation is trivial mod 2.)
    Then, since $2 \tau_v$ has degree $2 \delta'$ for all finite places and $0 = 2 \delta' \bmod 2$ for all real places, again by Lemma \ref{lem2} we have that $2 (\tau_v)_v$ is orthogonal to $\Br_0(V)$. For each $\alpha \in \Br(V)$, since $e \alpha \in \Br_0(V)$, we have that $\alpha(2 e(\tau_v)_v) = (e  \alpha)(2 (\tau_v)_v) = 0 \in \Q/\Z$. So let $\xi = (\xi_v)_v := 2 e(\tau_v)_v \in \ker\left( \prod_{v \in \Omega_F} \widehat{\CH_0'(V_{F_v})} \to \Hom(\Br(V), \Q/\Z) \right)$. Then, since $N (\tau_v)_v = ((y)_{F_v})_v - u$, we have that 
    $n (\xi_v)_v = N (\tau_v)_v = ((y)_{F_v})_v - u \in \prod_{v \in \Omega_F}\widehat{\CH'_0(V_{F_v})}.$
    Hence, we have shown that, for any $n \geq 1$ and any $u \in \ker\left( \prod_{v \in \Omega_F} \widehat{\CH_0'(V_{F_v})} \to \Hom(\Br(V), \Q/\Z) \right)$, there is some $y \in \CH_0(V)$ and some $\xi \in \ker\left( \prod_{v \in \Omega_F} \widehat{\CH_0'(V_{F_v})} \to \Hom(\Br(V), \Q/\Z) \right)$ such that
    \begin{equation}\label{eq2}
    u = ((y)_{F_v})_v - n(\xi_v)_v \in \prod_{v \in \Omega_F}\widehat{\CH'_0(V_{F_v})}.
    \end{equation}
    Finally, we construct a global class which is compatible with the completed product. Let $u^{(1)} := u$. For $m \geq 1$, use \eqref{eq2} with $n:= m + 1$ and with $u^{(m)}$ in place of $u$ to find some $y^{(m)} \in \CH_0(V)$ and $u^{(m+1)} \in \left( \prod_{v \in \Omega_F} \widehat{\CH_0'(V_{F_v})}\right)^{\Br}$ with 
    $
    u^{(m)} = ((y^{(m)})_{F_v})_v + (m+1)u^{(m+1)}.
    $
    For $M \geq 2$, let $y'_M := \sum_{m=1}^{M-1}m! y^{(m)} \in \CH_0(V)$. Then the difference $y'_{M+1} - y'_M = M! y^{(M)} \in \CH_0(V)$, and
    \[
    u - ((y'_M)_{F_v})_v = M! u^{(M)} \in \prod_{v \in \Omega_F}\widehat{\CH'_0(V_{F_v})}.
    \]
    For $t \geq 1$, we take $M \geq 2$ with $t | M!$ and let $\eta_t := y'_M \bmod t \in \CH_0(V)/t$. Then $y'_{M+1} - y'_M = M! y^{(M)}$ implies that $\eta_t$ does not depend on $M$ and $\eta_{t'} \bmod t = \eta_t$ if $t | t'$. Moreover, $u - ((y'_M)_{F_v})_v = M! u^{(M)}$ implies that, if we write $\eta := (\eta_t)_{t \geq 1} \in \widehat{\CH_0(V)}$, then $(\eta)_{v, t} = u_{v, t}$ for all places $v$ and all levels $t$, as required.
\end{proof}

\begin{remark} \label{rem:K3} The following is a nice application of Proposition \ref{prop5}. Let $X$ be a K3 surface over a number field $k$, and suppose that $X(L)$ is dense in $X(\mathbb A_L)^{\Br(X_L)}$ with respect to the adelic topology for any finite extension $L/k$ (this has been conjectured by Skorobogatov). Then Conjecture (E) holds for $X_F$ for any finite extension $F/k$.
Indeed, for any finite extension $F/k$, the finiteness of $\Br(X_F)/\Br_0(X_F)$ is given by \cite[Theorem 1.2]{SZ08}. Moreover, \cite[Theorem 1.3]{Ier21} applies to $X_F$ and gives, for each modulus, the required approximation of 0-cycles simultaneously at all places. Proposition \ref{prop5} then applies and yields Conjecture (E) for $X_F$, without assuming a uniform bound on the exponents of the groups $A_0(X_{F_v})$ modulo their maximal divisible subgroups (cf. \cite[Remark (iii) following Theorem 1.3]{Ier21}).
\end{remark}

\section{Proof of Theorem \ref{mainthm} for the symmetric powers}
In this section, we put together all the results and the proof strategy outlined in the previous sections to prove Theorem \ref{mainthm}.

\begin{proof}[Proof of Theorem \ref{mainthm}] If $\dim X = 0$, then the theorem holds, so we may assume that $\dim X \geq 1$.
Fix a finite extension $F/k$, an integer $m \geq 1$ and $Y$ birational to $\Sym^m_X$ as in the statement of the theorem.  Fix $u= ((u_{v,n})_{n\geq 1})_{v \in \Omega_F} \in \left( \prod_{v \in \Omega_F} \widehat{\CH_0'(Y_{F_v})}\right)^{\Br}$. 
By hypothesis (2) in the statement of Theorem \ref{mainthm} and by Lemma \ref{lem1}(i), we have that $\Pic \Xbar$ is torsion-free as a $\Z$-module. Hence, by Lemma \ref{llz} (based on the results in \cite{LLZ}), we have, for any finite extension $L/k$, an isomorphism $\lambda_L : \Br(X_L)/\Br_0(X_L) \xrightarrow{\sim} \Br(Y_L)/\Br_0(Y_L)$ compatible with the restriction map. It follows that $\Br(Y_F)/\Br_0(Y_F)$ is finite as well.
Fix a closed point $x_0 \in X$ of degree $[k(x_0):k]$. For $n \geq 1$, let $\calP$ be the set of prime divisors of $n[k(x_0):k]$. We note that the same $\calP$ works for all finite extensions $L/F$, since $([x_0]_L) \in \CH_0(X_L)$ has degree $[k(x_0):k]$.  
For any such $L$, finite $S \subset \Omega_F$ and adelic point $(y_w)_w \in Y_L(\A_L)^{\Br(Y_L)\{\calP\}}$, we apply Proposition \ref{prop4} with $S_L:= \{ w \in \Omega_L: w | v \textrm{ for some } v \in S\}$ and get some $\tilde{y} \in \CH_0(Y_L)$ such that $\deg(\tilde{y}) = 1$ and $[(\tilde{y})_{L_w}]_n = [y_w]_n \in \CH_0(Y_{L_w})/n$ for all $w \in S_L$.

We apply Proposition \ref{prop2} with $V = Y_F$, using Proposition \ref{prop4} for the assumption on the approximation with a degree 1 element over any finite extension $L/F$; then, for any $d \in \Z$, for any $n \geq 1$, for any finite $S \subset \Omega_F$, and for any $z = (z_v)_v \in Z_{0, \Omega_F}^d(Y_F)^{\Br}$ we have a class $y' \in \CH_0(Y_F)$ with $\deg(y') = d$ and $[(y')_{F_v}]_n = [z_v]_n \in \CH_0(Y_{F_v})/n$ for all $v \in S$. 
The image of this latter congruence in $\CH'_0(Y_{F_v})/n$ is the approximation assumption required in Proposition \ref{prop5}. Moreover, for any fixed modulus level $N$, Proposition \ref{prop1} applied with $V = Y_F$, our given $u$ and the fixed $N$, gives the $z = (z_v)_v \in Z_{0, \Omega_F}^d(Y_F)^{\Br}$ with $[z_v]_N = u_{v, N} \in \CH'_0(Y_{F_v})/N$ for all $v \in \Omega_F$, as required in the proof of Proposition \ref{prop5}. 

Hence, we can apply Proposition \ref{prop5} with $V = Y_F$ and our given $u$ to get some $\tilde{u} \in \widehat{\CH_0(Y_F)}$ such that $[(\tilde{u})_{F_v}]_n = u_{v, n} \in \CH'_0(Y_{F_v})/n$ for all $n \geq 1$ and $v \in \Omega_F$.
This shows that 
\[\ker\left( \prod_{v \in \Omega_F} \widehat{\CH_0'(Y_{F_v})} \to \Hom(\Br(Y_F), \Q/\Z) \right) \subset \im \left( \widehat{\CH_0(Y_F)} \to  \prod_{v \in \Omega_F} \widehat{\CH_0'(Y_{F_v})}\right).\]
The reverse inclusion is standard (see e.g. \cite[\S1.1]{Wit}). Hence, Conjecture (E) holds for $Y_F$, as required. 
\end{proof}

\section{Proof of Theorem \ref{thmweil} for the Weil restrictions}
Finally, we prove an analogous result for the Weil restriction, given by Theorem \ref{thmweil}; most of the proof strategy of the previous sections still goes through, with minor modifications.

\begin{proof}[Proof of Theorem \ref{thmweil}]
Fix a finite extension $F/k$ and let
\[
    u := ((u_{v,n})_{n \geq 1})_{v \in \Omega_F} \in \left( \prod_{v \in \Omega_F} \widehat{\CH'_0(\mathfrak R_{K/k}(X)_{F_v})}\right)^{\Br}.
\]
We verify the hypotheses of Propositions \ref{prop2} and \ref{prop5} for $V = \mathfrak R_{K/k}(X)_F$.

We start by proving the finiteness of the relevant Brauer groups modulo constants.  For each finite extension $L/k$, consider the \'etale $L$-algebra $K \otimes_k L = \prod_{i=1}^s M_i$. Each $M_i$ carries the $K$-structure induced by $K \to K \otimes_k L \to M_i$; we set $X_{M_i} := X \times_K M_i$ for that structure. By the properties of the Weil restriction, we have
$
    \mathfrak R_{K/k}(X)_L = \prod_{i=1}^s \mathfrak R_{M_i/L}(X_{M_i}).
$
In particular $\mathfrak R_{K/k}(X)_L$ is smooth, projective and geometrically integral. By (2) and Lemma \ref{lem1}(i), $\Pic(X_{\overline{K}})$ is torsion-free. Pullback by the canonical map $\mathfrak R_{M_i/L}(X_{M_i})_{M_i} \to X_{M_i}$ followed by corestriction to $\mathfrak R_{M_i/L}(X_{M_i})$ induces an isomorphism modulo constants. Each Weil restriction factor has torsion-free geometric Picard group. Hence, summing the pullbacks from the factors gives an isomorphism
\begin{equation} \label{eqbrweil}
    \bigoplus_{i=1}^s \frac{\Br(X_{M_i})}{\Br_0(X_{M_i})} \xrightarrow{\sim} \frac{\Br(\mathfrak R_{K/k}(X)_L)}{\Br_0(\mathfrak R_{K/k}(X)_L)}
\end{equation}
by \cite[(3.1), Props 3.5(b),(c) and 3.6(a),(c), Remark 3.7]{LLZ}. In particular, $\frac{\Br(\mathfrak R_{K/k}(X)_L)}{\Br_0(\mathfrak R_{K/k}(X)_L)}$ is finite since $\bigoplus_{i=1}^s \frac{\Br(X_{M_i})}{\Br_0(X_{M_i})}$ is finite by (2).
Now let $b \in X$ be a closed point. For the modulus $n \geq 1$ in Proposition \ref{prop2}, choose a finite set $\calP$ of primes containing every prime divisor of $n[K(b):K]$. Taking $L = F$ in \eqref{eqbrweil} gives the finiteness required by Lemma \ref{lemsurj} for $\mathfrak R_{K/k}(X)_F$ over $F$; the lemma yields the auxiliary field over $F$ for the primes in $\calP$ used in the proof of Proposition \ref{prop2}.

Next, we show that the hypothesis on the approximation of an adelic point in degree one holds.
Indeed, let $L/F$ be finite, let $T \subset \Omega_L$ be finite, and let $(t_w)_w \in  \mathfrak R_{K/k}(X)_L(\A_L)^{\Br(\mathfrak R_{K/k}(X)_L)\{\calP\}}$. If we write  $ M_i \otimes_L L_w = \prod_{\nu | w} (M_i)_\nu$, then, for $w \in \Omega_L$, the point $t_w$ corresponds to
$  (x_{i,\nu})_{i,\nu | w} \in \prod_{i=1}^s \prod_{\nu | w} X_{M_i}((M_i)_\nu).$

Fix $1 \leq i \leq s$ and let $\alpha \in \Br(X_{M_i})\{\calP\}$. Let $\phi_i(\alpha) \in \Br(\mathfrak R_{K/k}(X)_L)$ be its image under the map $\phi_i: \Br(X_{M_i}) \to \Br(\mathfrak R_{K/k}(X)_L)$ induced by the 
pullback along the canonical map $\mathfrak R_{M_i/L}(X_{M_i})_{M_i} \to X_{M_i}$,
then the corestriction along $\mathfrak R_{M_i/L}(X_{M_i})_{M_i} \to \mathfrak R_{M_i/L}(X_{M_i})$, and then the pullback along the $i$-th projection $\mathfrak R_{K/k}(X)_L = \prod_{j=1}^s \mathfrak R_{M_{j}/L}(X_{M_{j}})  \to \mathfrak R_{M_i/L}(X_{M_i})$. We note that the order of $\phi_i(\alpha)$ divides the order of $\alpha$. Since evaluation commutes with finite \'etale corestriction \cite[(3.1) and the pairing preceding Cor 3.8]{LLZ}, we get
    \[\phi_i(\alpha)(t_w) = \sum_{\nu | w} \cores_{(M_i)_\nu/L_w}\left(\alpha(x_{i,\nu})\right) \in  \Br(L_w)\]
    and 
    \[\sum_{\nu \in \Omega_{M_i}} \inv_\nu \alpha(x_{i,\nu}) = \sum_{w \in \Omega_L} \inv_w \phi_i(\alpha)(t_w) = 0 \in \Q/\Z.\]

The pullback $[b]_{M_i} \in \CH_0(X_{M_i})$ has degree $[K(b):K]$. Applying Lemma \ref{lem4} to $X_{M_i}$, to $(x_{i,\nu})_{\nu \in \Omega_{M_i}}$, to the modulus $n$, and to $[b]_{M_i}$, using (1) and (2), we get  $\tilde{x}_i \in \CH_0(X_{M_i})$ with $\deg(\tilde{x}_i) = 1$, $(\tilde{x}_i)_{(M_i)_\nu} \equiv [x_{i,\nu}] \pmod{n \CH_0(X_{(M_i)_\nu})}$ for $\nu | w$ and $ w \in T$.
Following the notation of Lemma \ref{lemweil}, let
\[
    \tilde{t} := \bigwedge_{i=1}^s \textrm{\normalfont Weil}_{M_i/L}(\tilde{x}_i) \in \CH_0(\mathfrak R_{K/k}(X)_L);
\]
then $\deg_L \tilde{t} = \prod_{i=1}^s (\deg \tilde{x}_i)^{[M_i:L]} = 1$.
For $w \in T$, Lemma \ref{lemweil}(iv), (iii) and multilinearity of the exterior product give
\[(\tilde{t})_{L_w} = \bigwedge_{i,\nu | w} \textrm{\normalfont Weil}_{(M_i)_\nu/L_w}\left((\tilde{x}_i)_{(M_i)_\nu}\right) \equiv \bigwedge_{i,\nu | w} \textrm{\normalfont Weil}_{(M_i)_\nu/L_w}([x_{i,\nu}]) = [t_w] \bmod{n \CH_0(\mathfrak R_{K/k}(X)_{L_w})},\]
where in the last equality we use \cite[Lemma 2.4]{Kar}.

Finally, since the hypotheses apply, we can use  Proposition \ref{prop2} with $V = \mathfrak R_{K/k}(X)_F$, with the same set of primes $\calP$ chosen for each $n$ above. Then, for any $d \in \Z$, any $n \geq 1$, any finite set of places $S \subset \Omega_F$, and any $(z_v)_v \in Z_{0,\Omega_F}^d(\mathfrak R_{K/k}(X)_F)^{\Br}$, we get $t' \in \CH_0(\mathfrak R_{K/k}(X)_F)$ of degree $d$ with $[(t')_{F_v}]_n = [z_v]_n \in \CH_0(\mathfrak R_{K/k}(X)_{F_v})/n$ for $v \in S$; moreover, these congruences descend to $\CH'_0(\mathfrak R_{K/k}(X)_{F_v})/n$. Proposition \ref{prop5} applied to $\mathfrak R_{K/k}(X)_F$ and $u$ gives $\tilde{u} \in \widehat{\CH_0(\mathfrak R_{K/k}(X)_F)}$ with $[(\tilde{u})_{F_v}]_n = u_{v,n}$ for all $v \in \Omega_F$ and $n \geq 1$. Reciprocity gives the other inclusion in the equality of image and kernel of the Conjecture (E) complex, as required.
\end{proof}

\bibliographystyle{alpha}
\bibliography{refs}

\end{document}